\documentclass{article}
\usepackage{cite}
\usepackage[tbtags]{amsmath}
\usepackage{enumerate}
\usepackage{amssymb,amsthm}
\usepackage{csquotes}
\usepackage{appendix}
\usepackage{enumitem}
\usepackage{xcolor}
\newif\ifRmark
\Rmarkfalse
\definecolor{RevisionBlue}{RGB}{0,74,202}

\newif\ifEnglishBlue
\EnglishBluefalse

\newcommand{\Rcut}[1]{\ifRmark\vadjust{\vbox to 0pt{\kern-9pt\hbox to \linewidth{\hfill
 \rlap{\kern4pt\textcolor{RevisionBlue}{\sffamily\scriptsize D#1}}}\vss}}\fi}
\usepackage{titlesec,hyperref}
\hypersetup{colorlinks=false, pdfborder={0 0 0},
  linkbordercolor={1 0 0}, citebordercolor={0 1 0}}
\hypersetup{pdftitle={Global approximate controllability of two-dimensional MHD by two localized controls in the velocity equation},
  pdfauthor={Mingshan Lin and Qiang Tao},pdfsubject={Version 2.9},
  bookmarksnumbered=true,bookmarksopen=true,bookmarksopenlevel=1,bookmarksdepth=3}
\usepackage{verbatim}
\usepackage{needspace,etoolbox}
\DeclareFontFamilySubstitution{TS1}{cmr}{lmr}
\usepackage{fancyhdr}
\usepackage[margin=2.5cm]{geometry}
\usepackage{indentfirst} 

\numberwithin{equation}{section}
\newtheorem{theorem}{Theorem}[section]
\newtheorem{proposition}[theorem]{Proposition}
\newtheorem{lemma}[theorem]{Lemma}
\newtheorem{corollary}[theorem]{Corollary}
\theoremstyle{definition}
\theoremstyle{remark}\newtheorem{remark}{Remark}[section]

\newcommand{\RR}{\mathbb R}\newcommand{\dd}{\,\mathrm d}
\newcommand{\Div}{\operatorname{div}}\newcommand{\supp}{\operatorname{supp}}

\newcommand{\X}{\mathcal X}\newcommand{\eps}{\varepsilon}

\newcommand{\wh}{\widehat}\newcommand{\wt}{\widetilde}

\newcommand{\T}{\mathbb T^2}
\newcommand{\Z}{\mathbb Z}
\newcommand{\PP}{\mathbb P}
\newcommand{\avg}[1]{\langle #1\rangle}

\newcommand{\diver}{\Div}

\newcounter{proofstep}

\AtBeginEnvironment{proof}{\setcounter{proofstep}{0}}
\newcommand{\stepheading}[1]{\leavevmode\refstepcounter{proofstep}\emph{Step \theproofstep. #1.}}

\begin{document}

\title{Global approximate controllability of two-dimensional\\
MHD by two localized controls in the velocity equation\thanks{%
    \textbf{Funding}\enspace
    Qiang Tao is partially supported by the National Natural Science Foundation of China (Grant No.~12471423), the Guangdong Basic and Applied
    Basic Research Foundation (Grant No.~2025A1515010485), and the Shenzhen Science and Technology Program
    (Grant Nos.~\mbox{JCYJ20241202124209011} and \mbox{RCJC20221008092753082}).}}
\author{
    Mingshan Lin$^{1}$, Qiang Tao$^{1,}$\thanks{Corresponding author.
    \href{mailto:taoq@szu.edu.cn}{\texttt{taoq@szu.edu.cn}}. } and Cui Wang$^{1}$
    \\
    \quad
    $^1\mbox{School}$ of Mathematical Sciences, Shenzhen University, \\
    Shenzhen 518060, China
}
\date{}
\maketitle
\hypersetup{pdfborder={0 0 1}}

\begin{abstract}
In this paper, we study the incompressible magnetohydrodynamic equations with viscosity and magnetic diffusion
on the two-dimensional torus. The controls are the time-dependent amplitudes of two fixed forces
acting only in the velocity equation. The control region can be any open set containing two smooth
closed curves whose union has a simply connected complement. We prove global approximate
controllability in any positive time when the initial and target magnetic fields have the same
nonzero mean. For smooth data, we can approximate both targets in any prescribed Sobolev norm
by smooth controls. The mean velocity is controlled exactly. If the magnetic field has
zero mean, we can approximate any smooth divergence-free velocity while driving the
magnetic field arbitrarily close to zero. In this case, a nonzero initial magnetic field cannot
be steered arbitrarily close to itself at any fixed positive time.
The same forces suffice for the Navier--Stokes equations. For both systems, two scalar controls
are optimal when the target mean velocity is arbitrary.
\end{abstract}
\setlength{\jot}{2pt}
\setlength{\abovedisplayskip}{4.5pt plus 2pt minus 1pt}
\setlength{\belowdisplayskip}{4.5pt plus 2pt minus 1pt}
\setlength{\abovedisplayshortskip}{2pt plus 1pt}
\setlength{\belowdisplayshortskip}{3pt plus 1pt minus 1pt}
\titlespacing*{\section}{0pt}{12pt plus 2pt minus 1pt}{6pt plus 1pt}
\titlespacing*{\subsection}{0pt}{9pt plus 2pt minus 1pt}{4pt plus 1pt}

\section{Introduction}\label{sec:1}
\subsection{The control problem and main results}\label{sec:1.1}
Let $\mathbb T=\RR/(2\pi\Z)$ and let $\omega$ be an open subset of $\T$. For $T>0$,
we consider the incompressible magnetohydrodynamic (MHD) equations on $(0,T)\times\T$
\begin{equation}\label{1.1}
 \left\{\begin{aligned}
 &\partial_t u-\nu\Delta u+(u\cdot\nabla)u+\nabla p=(B\cdot\nabla)B+F,\\
 &\partial_t B-\eta\Delta B+(u\cdot\nabla)B=(B\cdot\nabla)u,\\
 &\diver u=\diver B=0,\qquad (u,B)|_{t=0}=(u_0,B_0).
 \end{aligned}\right.
\end{equation}
Here $u$, $B$ and $p$ denote the velocity, the magnetic field and the total pressure, respectively.
The kinematic viscosity $\nu$ and the magnetic diffusivity $\eta$ are positive constants.
The control acts only in the momentum equation through a body force of the form
\begin{equation}\label{1.2}
 F(t,x)=\sum_{j=1}^{d}g_j(t)F_j(x),\qquad
 F_j\in C_c^\infty(\omega;\RR^2),\qquad g_j\in C_c^\infty(0,T;\RR).
\end{equation}
The vector fields $F_j$ are fixed, and the scalar functions $g_j$ are the controls.
We require the forces $F_j$ to have compact support in $\omega$. Their Leray projections $\PP F_j$
need not satisfy this support condition.

Throughout the paper we assume that there exist two smooth closed curves $\Gamma_1,\Gamma_2$ such that
\begin{equation}\label{1.3}
                \Gamma_1\cup\Gamma_2\subseteq\omega,\qquad \T\setminus(\Gamma_1\cup\Gamma_2)\quad\text{is simply connected}.
\end{equation}
For example, the coordinate circles $\Gamma_1=\mathbb T\times\{0\}$ and
$\Gamma_2=\{0\}\times\mathbb T$ satisfy \eqref{1.3} whenever $\omega$ contains their union.
Indeed, the complement of their union is an open square. Thus one may take $\omega$ to be the
union of two arbitrarily thin strips around these circles. We use \eqref{1.3} only to construct the
forces in Section~\ref{sec:2.2}.

We use normalized Lebesgue measure on $\T$ and its restriction to each measurable subset.
We write
\[
 \avg f=(2\pi)^{-2}\int_{[0,2\pi]^2}f(x)\dd x,\qquad \wh f(k)=\avg{f(x)e^{-ik\cdot x}},\qquad
 \|f\|_{H^s}^2=\sum_{k\in\Z^2}(1+|k|^2)^s|\wh f(k)|^2.
\]
Here $\avg f$ denotes the spatial mean of $f$. For $s\ge0$, we set
\[
 H_\sigma^s=\{v\in H^s(\T;\RR^2):\diver v=0\},\qquad
 C^\infty_\sigma=C^\infty(\T;\RR^2)\cap H^0_\sigma,\qquad
 \X^s=H_\sigma^s\times H_\sigma^s.
\]
In particular, vector fields in $H_\sigma^s$ need not have zero mean. We endow $\X^s$ with the norm
$\|(u,B)\|_{\X^s}=(\|u\|_{H^s}^2+\|B\|_{H^s}^2)^{1/2}$.
Integrating \eqref{1.1} over $\T$ and using periodicity and $\diver u=\diver B=0$, we obtain
\begin{equation}\label{1.4}
 \avg{B(t)}=\avg{B_0},\qquad
 \frac{\mathrm d}{\mathrm dt}\avg{u(t)}=\avg{F(t)}.
\end{equation}
Thus the spatial mean of the magnetic field is conserved. By \eqref{1.2}, the change in the mean velocity satisfies
\begin{equation}\label{1.5}
 \avg{u(T)}-\avg{u_0}=\sum_{j=1}^d\avg{F_j}\int_0^T g_j(t)\dd t.
\end{equation}
Since $|\avg{u(T)-u_1}|\le\|u(T)-u_1\|_{L^2}$, approximate controllability for arbitrary target
velocities requires $\operatorname{span}\{\avg{F_1},\ldots,\avg{F_d}\}=\RR^2$. Hence $d\ge2$.
Our main result shows that two scalar controls suffice to steer both fields whenever the initial
and target magnetic fields have the same nonzero mean.

\begin{theorem}\label{thm:main}
Assume \eqref{1.3}. There exist $F_1,F_2\in C_c^\infty(\omega;\RR^2)$, depending only on
$\omega$, with the following property. Let $T,\nu,\eta>0$, let $r\ge0$ be an integer and let $\eps>0$.
For any $u_0,B_0,u_1,B_1\in C^\infty_\sigma$ such that
\[
                         \avg{B_0}=\avg{B_1}=m\ne0,
\]
there exist controls $g_1,g_2\in C_c^\infty(0,T;\RR)$ such that the unique solution $(u,B)$ of
\eqref{1.1} with $F=g_1F_1+g_2F_2$ satisfies
\begin{equation}\label{1.6}
 \|u(T)-u_1\|_{H^r}+\|B(T)-B_1\|_{H^r}<\eps,\qquad
 \avg{u(T)}=\avg{u_1}.
\end{equation}
Moreover, $(u,B)\in C([0,T];\X^k)\cap L^2(0,T;\X^{k+1})$ for every integer $k\ge0$.
The minimum number of scalar controls in \eqref{1.2} is two when $\avg{u_1}$ is arbitrary.
\end{theorem}

\begin{remark}\label{rem:1.1}
For a given velocity $u$, the induction equation is linear and homogeneous in $B$.
In particular, $B_0=0$ implies $B(t)=0$ for all $t$. Even if $B_0\ne0$, the condition
$\avg{B_0}=\avg{B_1}$ alone does not suffice for approximate controllability.
Indeed, if $\avg{B_0}=0$ and $B_0\ne0$, Corollary~\ref{cor:zero} shows that $B(T)$ cannot be
arbitrarily close to $B_0$ at any fixed time $T>0$. For each $m\ne0$, Theorem~\ref{thm:main}
establishes global approximate controllability in the class of smooth divergence-free states with
$\avg B=m$. The fields $B_0$ and $B_1$ may vanish at some points, and the same $F_1,F_2$
can be used for all $m\ne0$.
\end{remark}

The controls $g_1,g_2$ may depend on the initial and target states, $T,\nu,\eta,r$ and $\eps$.
Taking $r=n$ and $\eps=1/n$ in Theorem~\ref{thm:main} for $n\ge1$, we obtain a sequence of
smooth controls for which the terminal states converge to $(u_1,B_1)$ in every fixed Sobolev
norm. By Sobolev embedding, the convergence also holds in $C^\infty(\T)$.

To state the result for magnetic fields of zero mean, we use the decomposition
\[
 B=m+\nabla^\perp\phi,\qquad m=\avg B,\qquad \avg\phi=0,\qquad
 \nabla^\perp=(-\partial_2,\partial_1).
\]
We call $\phi$ the magnetic potential. In both corollaries below, $F_1,F_2$ are as in Theorem~\ref{thm:main}.

\begin{corollary}\label{cor:zero}
Let $u_0,B_0,u_1\in C^\infty_\sigma$ with $\avg{B_0}=0$. For every $T,\nu,\eta>0$, every integer $r\ge0$ and every
$\eps>0$, there exist controls $g_1,g_2\in C_c^\infty(0,T;\RR)$ such that the solution of \eqref{1.1} with $F=g_1F_1+g_2F_2$
satisfies \eqref{1.6} with $B_1=0$. If $B_0=\nabla^\perp\phi_0\ne0$ and $\avg{\phi_0}=0$, then every smooth
solution of \eqref{1.1} satisfies
\[
 \|B(T)-B_0\|_{L^2}\ge (1-e^{-\eta T})\|\phi_0\|_{L^2},\qquad T>0.
\]
\end{corollary}

\needspace{12\baselineskip}
Taking $B_0=0$ in Corollary~\ref{cor:zero}, we obtain the following result for the Navier--Stokes equations.

\begin{corollary}\label{cor:ns}
Let $T,\nu>0$ and let $r\ge0$ be an integer. For any $u_0,u_1\in C^\infty_\sigma$ and $\eps>0$, there exist
$g_1,g_2\in C_c^\infty(0,T;\RR)$ such that the solution of
\begin{equation}\label{1.7}
\left\{\begin{aligned}
 &\partial_t u-\nu\Delta u+(u\cdot\nabla)u+\nabla p
     =g_1(t)F_1(x)+g_2(t)F_2(x),\\
 &\diver u=0,\qquad u|_{t=0}=u_0
\end{aligned}\right.
\end{equation}
on $(0,T)\times\T$ satisfies
\[
        \|u(T)-u_1\|_{H^r}<\eps,\qquad \avg{u(T)}=\avg{u_1}.
\]
The minimum dimension of a fixed linear space of body forces with this property is two.
\end{corollary}

\begin{remark}\label{rem:1.2}
Corollary~\ref{cor:ns} uses two time-independent vector fields under the geometric
assumption \eqref{1.3} of Nersesyan and Rissel \cite{NR2025b}. As shown in Section~\ref{sec:2.2},
this assumption allows us to represent any constant vector as the Leray projection of a force
supported in $\omega$. We do not require the forces to be divergence-free, and their Leray
projections may have support on the whole torus. In this class, \eqref{1.5} shows that two
controls are necessary if the mean of the target velocity is arbitrary.
\end{remark}

We next estimate the cost of steering the magnetic field close to $m+\nabla^\perp\phi_1$
from the initial state $(u_0,B_0)=(0,m)$. For fixed $T>0$, $\phi_1$ and $0<\eps<\|\phi_1\|_{L^2}$,
the cost is bounded below by a positive multiple of $|m|^{-1}$ as $m$ tends to zero.
This lower bound holds for arbitrary body forces in the momentum equation.

\begin{proposition}\label{prop:cost}
Let $T,\eps>0$, $m\in\RR^2\setminus\{0\}$ and $\phi_1\in H^1(\T;\RR)$ with $\avg{\phi_1}=0$.
Set $u_0=0$, $B_0=m$ and $B_1=m+\nabla^\perp\phi_1$.
Suppose that $(u,B)$ is a smooth solution of \eqref{1.1} with $F\in L^2(0,T;L^2(\T;\RR^2))$.
If $\|B(T)-B_1\|_{L^2}<\eps$, then
\begin{equation}\label{1.8}
 \|F\|_{L^2(0,T;L^2)}\ge
 \frac{\sqrt3\,(\|\phi_1\|_{L^2}-\eps)_+}{|m|\,T^{3/2}},
 \qquad y_+=\max\{y,0\}.
\end{equation}
\end{proposition}

\subsection{Background and previous results}\label{sec:1.2}
Early results on the controllability of the MHD equations were mainly local.
For the incompressible system in bounded domains, Barbu, Hav\^arneanu, Popa and Sritharan
\cite{BHPS2003,BHPS2005} established local exact controllability to stationary solutions.
Hav\^arneanu, Popa and Sritharan subsequently treated multiply connected domains
\cite{HPS2006} and the two-dimensional case \cite{HPS2007}. In three dimensions,
Badra \cite{B2014} proved local controllability to trajectories by means of controls
acting on both fields in an arbitrarily small open set. For the planar compressible MHD equations,
Tao \cite{T2018} established local exact controllability to a constant state by boundary controls.
Tao, Yao and Yin \cite{TYY2025} studied the two-dimensional incompressible MHD equations in a
bounded domain with controls acting only on the velocity. They imposed the no-slip boundary condition on the velocity and the perfectly
insulating boundary condition on the magnetic field. By reducing the induction equation to a
scalar parabolic equation and deriving a Carleman estimate for the coupled system, they proved
local exact controllability to a class of trajectories by means of distributed controls
supported in an arbitrarily small open set.

Global controllability has received increasing attention in recent years. For the viscous and
resistive MHD equations with coupled Navier slip boundary conditions, Rissel and Wang
\cite{RW2024} proved small-time global approximate controllability by boundary controls.
In a rectangle, Liao \cite{L2024} established global exact controllability by combining
controls on the lateral sides with small distributed forces. For the periodic problem,
Galan \cite{G2011} proposed an approach to approximate controllability with controls in
both equations and subsequently proved global approximate controllability on the
three-dimensional torus \cite{G2013}.
In the absence of magnetic diffusion, the transport of magnetic field lines imposes additional
constraints on the attainable states. For ideal MHD, we refer to Kukavica, Novack and Vicol
\cite{KNV2022}, Rissel \cite{R2025a} and Kukavica and O\.{z}a\'nski \cite{KO2026}.
For the three-dimensional viscous non-resistive system, Liao, Sueur and Zhang \cite{LSZ2026}
studied approximate null controllability and Lagrangian controllability. For examples in
which magnetic diffusion allows the topology of magnetic field lines to change, see
Caro, Ciampa and Luc\`a \cite{CCL2025} and Ciampa \cite{C2024}.

When the magnetic field vanishes identically, the MHD equations reduce to the incompressible
Navier--Stokes equations. A central question in the control of the latter system is whether
one can restrict the force to a fixed finite-dimensional space of vector fields supported
in a prescribed open set. For localized controls without a restriction on the dimension
of the control space, we refer to Coron and Fursikov \cite{CF1996} and Fursikov and
Imanuvilov \cite{FI1999}. Agrachev and Sarychev \cite{AS2005,AS2006} established
controllability results for the Navier--Stokes and Euler equations by forcing finitely many
Fourier modes. For the three-dimensional Navier--Stokes equations, Shirikyan
\cite{S2006,S2007} proved approximate controllability and exact controllability in
finite-dimensional projections. Nersesyan \cite{N2021} obtained approximate controllability
by studying the Euler equations linearized about a suitable trajectory.

Forcing finitely many Fourier modes does not directly yield localized controls, since a
trigonometric polynomial that vanishes on a nonempty open set vanishes identically. Agrachev \cite{A2014}
asked whether one can achieve controllability with a fixed finite-dimensional space of
divergence-free forces supported in a prescribed open set. On $\T$, Nersesyan and Rissel
\cite{NR2025b} established global approximate controllability under \eqref{1.3} using four
scalar controls, a rescaling parameter and time-dependent vector fields. Buffe, Duca and
Parada \cite{BDP2026} constructed eight fixed vector fields in two dimensions and twenty-four
in three dimensions, all with support in an arbitrarily small ball.

Reducing the number of controls has also attracted interest for systems in which the
Navier--Stokes equations are coupled to another evolution equation. A natural question is
whether one can control the entire system by acting on a single equation.
In the two-dimensional Boussinesq system, the temperature enters the momentum equation
through the buoyancy force. Nersesyan and Rissel \cite{NR2025a} proved global approximate controllability by
means of a localized control acting only on the temperature. Rissel \cite{R2025b} constructed
finite-dimensional control spaces for the Boussinesq system with forces supported in an
arbitrary nonempty open set.
For the MHD equations on the three-dimensional torus, De Nitti, Rissel and Xu \cite{DRX2026}
proved approximate controllability for data of zero mean by acting only on the magnetic field.
Their magnetic forcing depends on a fixed potential and two scalar functions of time. They also considered a localized magnetic force supported in a thin sheet, in which
case they used an additional scalar control in the velocity equation.

In the present paper, the controls act only in the velocity equation. By \eqref{1.5}, at least two scalar controls are needed to prescribe the mean velocity. Do two fixed forces supported in $\omega$ suffice to approximate both the velocity
and the magnetic field? Under \eqref{1.3}, Theorem~\ref{thm:main} answers this question affirmatively for
smooth divergence-free data with a common nonzero magnetic mean. As in \cite{TYY2025}, we
introduce a scalar magnetic potential. On the torus, the decomposition of $B$ also contains
its spatial mean $m$. The stretching term $(m\cdot\nabla)u$ leads to a source term in the
equation for the potential. We use this source term to generate the prescribed magnetic fluctuations.
Our construction combines translations and shear flows with magnetic diffusion, without
invoking the local saturation argument in \cite{BDP2026} or the controllability result for
the linearized induction equation in \cite{DRX2026}.

\subsection{Outline of the proof}\label{sec:1.3}
In Section~\ref{sec:2}, we construct $F_1$ and $F_2$ so that
\[
 \PP F_1=v,\qquad \PP F_2=w+\nabla^\perp\rho,\qquad
 v=(1,\sqrt2),\quad w=(0,1),\quad \wh\rho(k)\ne0\quad(k\ne0).
\]
The vectors $v,w$ form a basis of $\RR^2$. Since the line $\{\ell v:\ell\in\RR\}$ is dense
in $\T$, finite linear combinations of translates of $\nabla^\perp\rho$ along this line
approximate every smooth divergence-free vector field of zero mean. We use the first control
to translate the solution along $v$ and the second to generate the required linear combination.
The translation vanishes at both endpoints of the control interval. In the moving frame, the
large transport terms cancel. At the end of this short interval, the velocity is close to the prescribed
target and the magnetic field is close to its initial value.

Then, approximation results for the ideal induction equation and the magnetic diffusion equation are established in Section 3. The construction consists of alternating the unforced MHD evolution with instantaneous changes in the velocity that leave the magnetic field unchanged. Starting with a
shear flow of large amplitude, we let the unforced system evolve for a short time. After
rescaling time, the magnetic field approximates the solution of the ideal induction equation. By decomposing a divergence-free trigonometric polynomial of zero mean
into shear flows, we extend this approximation to any smooth divergence-free velocity of
zero mean. To approximate pure magnetic diffusion, we divide the time
interval into short subintervals and set the velocity to zero at the start of each one.

Later, in Section~\ref{sec:4}, we use magnetic diffusion and the ideal induction equation to control
the magnetic potential. Writing $m=(m_1,m_2)$ and $u=(u^{(1)},u^{(2)})$, we obtain
\[
 \partial_t\phi+u\cdot\nabla\phi-\eta\Delta\phi
 =m_1\big(u^{(2)}-\avg{u^{(2)}}\big)-m_2\big(u^{(1)}-\avg{u^{(1)}}\big).
\]
If $m=0$, the $L^2$ norm of $\phi$ decays at least as fast as $e^{-\eta t}$. This decay
explains the obstruction in Corollary~\ref{cor:zero}. For any $m$, we can make $\phi$
arbitrarily small by applying two shear flows in perpendicular directions, each followed
by magnetic diffusion. The first shear transfers most of the energy of the modes with
$k_2\ne0$ to high frequencies. After diffusion, the potential is close in $L^2$ to a function of $x_1$ alone. The second shear and diffusion make this remaining part small. For the relation between mixing and diffusion, see \cite{CKRZ2008,CDE2020}.
For enhanced dissipation by shear flows and for alternating shear flows on $\T$, see
\cite{BC2017,ABN2022} and \cite{ELM2025}, respectively. In our construction the diffusion
times are fixed in advance. We then choose the amplitudes and frequencies of the shears.

When $m\ne0$, the main difficulty is to approximate an arbitrary potential of zero mean starting from $\phi=0$. For $k\ne0$, write $\wh u(k)=c_k(-k_2,k_1)$. The $k$th Fourier coefficient of the
source term is $c_k(m\cdot k)$. Hence the source term alone cannot generate modes with
$m\cdot k=0$. We recover these modes through transport, without dividing by $m\cdot k$.

Suppose, for instance, that $m_1\ne0$. We first truncate the Fourier series of the target
potential and compensate for the final diffusion on these finitely many modes. We write the
resulting polynomial as $q(x_1)+g(x)$, where $g$ has zero mean in $x_2$. A vertical shear
generates $q(x_1)+\lambda\sin(Nx_1)$ through the source term. We then choose a second
divergence-free velocity $W=(W_1,W_2)$ so that
\[
 -W_1\partial_1\big(\lambda\sin(Nx_1)\big)
 =2g(x)\cos^2(Nx_1)=g(x)+g(x)\cos(2Nx_1).
\]
Thus transport produces the missing term $g$ together with a high-frequency remainder.
The bound $N\|W_1\|_{L^\infty}+\|W_2\|_{L^\infty}\le C/\lambda$ allows us to estimate the transport
error uniformly in $N$. We first choose $\lambda$ sufficiently large to make this error small. With
$\lambda$ fixed, we then choose $N$ sufficiently large for diffusion to damp the high-frequency terms.

Finally, in Section~\ref{sec:5}, we approximate each instantaneous change of velocity by
smooth controls acting over a short interval. By shortening one interval of unforced
evolution, we keep the terminal time equal to $T$. The construction also ensures that
$\avg{u(T)}=\avg{u_1}$.

\section{Short-time control of the velocity}\label{sec:2}

\subsection{Global well-posedness and continuous dependence on the initial data}\label{sec:2.1}

In what follows, both the velocity and the magnetic field are allowed to have nonzero spatial means. For the well-posedness
of the two-dimensional MHD equations, we refer to Sermange and Temam \cite{ST1983}. Throughout the
paper, $C$ denotes a positive constant that may change from line to line. Subscripts indicate
its dependence on the parameters.

The Fourier symbol of the Leray projection $\PP$ is $I-k\otimes k/|k|^2$ for $k\ne0$ and $I$ for $k=0$.
It commutes with spatial derivatives and is the orthogonal projection from $H^s(\T;\RR^2)$ onto
$H_\sigma^s$. For any integer $s\ge3$, we use the product and commutator estimates
\begin{align}
 \|fg\|_{H^s}&\le C_s\|f\|_{H^s}\|g\|_{H^s},\label{2.1}\\
 \|v\cdot\nabla w\|_{H^{s-1}}&\le C_s\|v\|_{H^s}\|w\|_{H^s},\label{2.2}\\
 \sum_{|\alpha|\le s}\|[D^\alpha,v\cdot\nabla]w\|_{L^2}
 &\le C_s\big(\|\nabla v\|_{L^\infty}\|w\|_{H^s}+
                 \|v\|_{H^s}\|\nabla w\|_{L^\infty}\big).
 \label{2.3}
\end{align}
Estimates \eqref{2.1} and \eqref{2.2} follow from the algebra properties of $H^s(\T)$
and $H^{s-1}(\T)$, respectively. To prove \eqref{2.3}, we expand the commutator by
Leibniz's rule. For $|\alpha|\ge2$ and $\beta\le\alpha$ with $|\beta|\ge1$, set
$\theta=(|\beta|-1)/(|\alpha|-1)$. By H\"older's inequality and the Gagliardo--Nirenberg
inequality,
\[
 \|D^\beta v\cdot\nabla D^{\alpha-\beta}w\|_{L^2}
 \le C_s
 (\|\nabla v\|_{L^\infty}\|w\|_{H^s})^{1-\theta}
 (\|v\|_{H^s}\|\nabla w\|_{L^\infty})^\theta.
\]
Indeed, we estimate the two factors on the left in $L^{2/\theta}$ and $L^{2/(1-\theta)}$,
respectively, with the usual interpretation at $\theta=0,1$. For $|\alpha|=1$, the estimate
follows directly from H\"older's inequality. Applying Young's inequality and summing over
$\alpha$ and $\beta$, we obtain \eqref{2.3}.

For smooth solutions, set $E_s=\|u\|_{H^s}^2+\|B\|_{H^s}^2$. Since $u$ and $B$ are divergence-free, integration by
parts yields, for $|\alpha|\le s$,
\begin{align}
 &(u\cdot\nabla D^\alpha u,D^\alpha u)
  =(u\cdot\nabla D^\alpha B,D^\alpha B)=0,\notag\\
 &(B\cdot\nabla D^\alpha B,D^\alpha u)
  +(B\cdot\nabla D^\alpha u,D^\alpha B)=0,
  \label{2.4}
\end{align}
where $(\cdot,\cdot)$ denotes the $L^2$ inner product.
We apply $D^\alpha$ to \eqref{1.1} and take the $L^2$ inner products of the resulting
equations with $D^\alpha u$ and $D^\alpha B$, respectively. The pressure term vanishes since
$\diver D^\alpha u=0$. Summing over $|\alpha|\le s$ with weights
$s!/((s-|\alpha|)!\alpha!)$ and using \eqref{2.3} and \eqref{2.4}, we obtain
\begin{align}
 \frac{\mathrm d}{\mathrm dt}E_s(t)+2\nu\|\nabla u\|_{H^s}^2+2\eta\|\nabla B\|_{H^s}^2
 &\le C_s(\|\nabla u\|_{L^\infty}+\|\nabla B\|_{L^\infty})E_s
           +2\|\PP F\|_{H^s}\sqrt{E_s}\notag\\
 &\le C_sE_s^{3/2}+2\|\PP F\|_{H^s}\sqrt{E_s}.
 \label{2.5}
\end{align}
The last inequality follows from $H^s(\T)\hookrightarrow W^{1,\infty}(\T)$.

To derive a global estimate, set $U=(u,B)$, $Z_j^2=\|\nabla u\|_{H^j}^2+\|\nabla B\|_{H^j}^2$
and $\kappa=\min\{\nu,\eta\}$. Taking the $L^2$ inner products of the equations
with $u$ and $B$ and using \eqref{2.4}, we find
\[
 \frac{\mathrm d}{\mathrm dt}E_0(t)+2\kappa Z_0^2\le E_0+\|\PP F\|_{L^2}^2.
\]
Gronwall's inequality therefore bounds $\sup_{0\le t\le T}E_0(t)+\int_0^T Z_0^2\dd t$
in terms of $E_0(0)$, $\|\PP F\|_{L^2(0,T;L^2)}$, $\kappa$ and $T$.
By H\"older's inequality applied to the Fourier series, $Z_j\le Z_0^{1-j/s}Z_s^{j/s}$
for $0<j<s$. For $1\le j=|\beta|\le s$, the two-dimensional Ladyzhenskaya inequality
$\|q\|_{L^4}^2\le C\|q\|_{L^2}\|q\|_{H^1}$ and interpolation yield
\[
 \|D^\beta U\|_{L^4}^2\le C Z_{j-1}Z_j
 \le C Z_0^{2(1-\theta_j)}Z_s^{2\theta_j},
 \qquad \theta_j=(j-1/2)/s.
\]
Each term in the commutator expansion is a product of derivatives of $U$ of orders
$i,j\ge1$ with $i+j\le s+1$. For $|\beta|=i$ and $|\gamma|=j$, H\"older's inequality
bounds the $L^2$ norm of this product by
\[
 \|D^\beta U\|_{L^4}\|D^\gamma U\|_{L^4}
 \le C_s Z_0^{2-\theta_i-\theta_j}Z_s^{\theta_i+\theta_j}
 \le C_s Z_0Z_s,
\]
since $\theta_i+\theta_j=(i+j-1)/s\le1$ and $Z_0\le Z_s$.
Thus the contribution of the commutators to the $H^s$ energy estimate is bounded by
\[
 C_s Z_0Z_s\sqrt{E_s}\le\kappa Z_s^2+C_{s,\kappa}Z_0^2E_s.
\]
Using this estimate in place of \eqref{2.3} and applying Young's inequality to the forcing term, we obtain
\[
 \frac{\mathrm d}{\mathrm dt}E_s(t)+\kappa Z_s^2\le C_{s,\kappa}(1+Z_0^2)E_s+\|\PP F\|_{H^s}^2.
\]
Since $Z_0^2\in L^1(0,T)$, Gronwall's inequality yields an a priori bound for $U$ in
$L^\infty(0,T;\X^s)\cap L^2(0,T;\X^{s+1})$.

For $(u_0,B_0)\in\X^s$ and $F\in L^2(0,T;H^s)$, the preceding estimates hold uniformly for
the Fourier--Galerkin approximations $U_N$ with $|k|\le N$, including the zero mode. The projected
equations and \eqref{2.2} yield a uniform bound on the time derivatives in $L^2(0,T;\X^{s-1})$.
The approximations are therefore equicontinuous in $\X^{s-1}$. By the compact embedding
$\X^s\hookrightarrow\X^{s-1}$ and the Arzel\`a--Ascoli theorem, a subsequence converges to $U$ in
$C([0,T];\X^{s-1})$. Since $s\ge3$, the embedding $H^{s-1}\hookrightarrow L^\infty$ implies that
along this subsequence $U_N\to U$ uniformly in space and time. Together with
$\nabla U_N\to\nabla U$ in $C([0,T];L^2)$, this yields convergence of the nonlinear terms
in $C([0,T];L^2)$.
Since $U\in L^2(0,T;\X^{s+1})$ and $\partial_t U\in L^2(0,T;\X^{s-1})$, the Lions--Magenes
lemma yields $U\in C([0,T];\X^s)$.

We next establish continuous dependence on the initial data. Let $(u^*,B^*)$ be a second
solution corresponding to the same force. Then $w=u-u^*$ and $h=B-B^*$ satisfy
\[
\left\{\begin{aligned}
 &\partial_t w-\nu\Delta w+\PP(u\cdot\nabla w-B\cdot\nabla h)
       =\PP(h\cdot\nabla B^*-w\cdot\nabla u^*),\\
 &\partial_t h-\eta\Delta h+u\cdot\nabla h-B\cdot\nabla w
       =h\cdot\nabla u^*-w\cdot\nabla B^*.
\end{aligned}\right.
\]
Set $Y_s=\|w\|_{H^s}^2+\|h\|_{H^s}^2$. Taking the $L^2$ inner products with $w$ and $h$ and
using \eqref{2.4}, we obtain
\[
 \frac{\mathrm d}{\mathrm dt}Y_0(t)
 \le C\big(\|\nabla u^*\|_{L^\infty}+\|\nabla B^*\|_{L^\infty}\big)Y_0(t).
\]
Uniqueness follows from $H^s\hookrightarrow W^{1,\infty}$ and Gronwall's inequality. For smooth solutions, \eqref{2.1} bounds the $H^s$ norms of the
right-hand sides by $C_s(\|u^*\|_{H^{s+1}}+\|B^*\|_{H^{s+1}})\sqrt{Y_s}$. Repeating the energy
estimate leading to \eqref{2.5} and writing $u=u^*+w$, $B=B^*+h$, we deduce that
\begin{equation}\label{2.6}
 \frac{\mathrm d}{\mathrm dt}Y_s(t)+2\nu\|\nabla w\|_{H^s}^2+2\eta\|\nabla h\|_{H^s}^2
 \le C_s\big(\|u^*\|_{H^{s+1}}+\|B^*\|_{H^{s+1}}+\sqrt{Y_s}\big)Y_s.
\end{equation}
If $Y_s\le1$ on $[0,t]$, Gronwall's inequality yields
\begin{equation}\label{2.7}
 \sqrt{Y_s(t)}\le\sqrt{Y_s(0)}
 \exp\!\left(C_s\int_0^t(1+\|u^*(\sigma)\|_{H^{s+1}}
                                  +\|B^*(\sigma)\|_{H^{s+1}})\dd\sigma\right).
\end{equation}
A continuity argument shows that \eqref{2.7} holds as long as its right-hand side is strictly
less than one.

For smooth initial data and a smooth force, we may take $s$ arbitrarily large. This proves
the regularity in Theorem~\ref{thm:main}. In particular, $U\in C([0,T];\X^k)$ for every integer $k\ge0$.
If $U\in C^j([0,T];\X^k)$ for all $k$, the projected equations imply that
$\partial_t U\in C^j([0,T];\X^k)$ for all $k$, since they involve at most two spatial
derivatives of $U$. Induction on $j$ and Sobolev embedding imply that $u$ and $B$ are
smooth on $[0,T]\times\T$. The pressure, normalized to have zero spatial mean, is also
smooth, since $\nabla p=(I-\PP)(F+B\cdot\nabla B-u\cdot\nabla u)$.

\subsection{Construction of the two localized forces}\label{sec:2.2}

We now construct the two forces $F_1$ and $F_2$ in \eqref{1.2}. We first show that any
constant vector $c=(c_1,c_2)\in\RR^2$ is the Leray projection of a smooth force supported in $\omega$.
The constant field $c$ is curl-free and, by \eqref{1.3}, the set
$\T\setminus(\Gamma_1\cup\Gamma_2)$ is simply connected. Hence there is a smooth function
$p_c$ on this set such that $\nabla p_c=c$. Choose $\chi\in C_c^\infty(\T\setminus(\Gamma_1\cup\Gamma_2))$
equal to one in a neighborhood of $\T\setminus\omega$ and extend $\chi p_c$ by zero to $\T$. Then
\begin{equation}\label{2.8}
 c-\nabla(\chi p_c)\in C_c^\infty(\omega;\RR^2),\qquad
 \PP\big(c-\nabla(\chi p_c)\big)=c.
\end{equation}
Indeed, $\nabla(\chi p_c)=c$ near $\T\setminus\omega$ and $\PP\nabla(\chi p_c)=0$ by periodicity and the definition of $\PP$.
See also \cite[Appendix A]{NR2025b}.

Choose a ball $B(x_*,r_*)\Subset\omega$ in a coordinate chart and a real-valued
$\zeta\in C_c^\infty(B(0,1))$ of integral one with respect to Lebesgue measure on $\RR^2$.
For $0<\lambda<r_*$,
set $\rho_\lambda(x)=\lambda^{-2}\zeta((x-x_*)/\lambda)$ in the ball and extend $\rho_\lambda$
by zero to $\T$. Then
\[
 \wh{\rho_\lambda}(k)
 =(2\pi)^{-2}e^{-ik\cdot x_*}
       \int_{\RR^2}\zeta(y)e^{-i\lambda k\cdot y}\dd y.
\]
For each $k\ne0$, the integral on the right is an entire function of $\lambda$ equal to one
at $\lambda=0$. Its zeros are therefore isolated. Since $\Z^2$ is countable, we can choose a
single $\lambda\in(0,r_*)$ such that $\rho=\rho_\lambda$ satisfies $\wh\rho(k)\ne0$ for
every $k\ne0$. Set $v=(1,\sqrt2)$, $w=(0,1)$ and $f=\nabla^\perp\rho$. We define
\begin{equation}\label{2.9}
 \begin{aligned}
 F_1&=v-\nabla(\chi p_v),&\qquad \PP F_1&=v,\\
 F_2&=w-\nabla(\chi p_w)+f,&\qquad \PP F_2&=w+f.
 \end{aligned}
\end{equation}
Thus $F_1,F_2\in C_c^\infty(\omega;\RR^2)$, with $\avg{F_1}=v$ and $\avg{F_2}=w$.
Moreover, $f$ has zero spatial mean and $\wh f(k)=ik^\perp\wh\rho(k)\ne0$ for every
$k\ne0$, where $k^\perp=(-k_2,k_1)$.

\subsection{Approximation by translates}\label{sec:2.3}

\begin{lemma}\label{lem:translate-density}
Let $V\in C^\infty_\sigma$ and write $\avg V=c_v v+c_w w$.
For every integer $s\ge0$ and every $\delta>0$, there exist
$\alpha_j,\ell_j\in\RR$, $1\le j\le J$, such that
\begin{equation}\label{2.10}
 \sum_{j=1}^J \alpha_j=c_w,\qquad
 \left\|V-\avg V-\sum_{j=1}^J \alpha_j f(\cdot+\ell_jv)\right\|_{H^s}<\delta.
\end{equation}
\end{lemma}

\begin{proof}
Choose $N$ so large that $\sum_{|k|>N}(1+|k|^2)^s|\wh V(k)|^2<\delta^2/4$.
Set
\[
 H(y)=c_w+\sum_{0<|k|\le N}
   \frac{k^\perp\cdot\wh V(k)}{i|k|^2\wh\rho(k)}
    e^{-ik\cdot y}.
\]
The denominators are nonzero by construction, and the conjugate symmetry of the Fourier coefficients
implies that $H$ is real-valued. Since $k\cdot\wh V(k)=0$, the orthogonality of the Fourier
modes yields
\begin{equation}\label{2.11}
 \int_{\T} H(y)\dd y=c_w,\qquad
 \int_{\T} H(y)f(x+y)\dd y
   =\sum_{0<|k|\le N}\wh V(k)e^{ik\cdot x}.
\end{equation}
Here the second identity follows from
$k^\perp(k^\perp\cdot\wh V(k))=|k|^2\wh V(k)$ for $k\ne0$.

Partition $\T$ into finitely many squares $D_j$ of diameter at most $d$,
up to sets of measure zero. Since $v$ has irrational slope, the line
$\{\ell v:\ell\in\RR\}$ is dense in $\T$. For each $j$, choose $\ell_j$
such that $\ell_jv$ belongs to the interior of $D_j$ modulo $2\pi$,
and set $\alpha_j=\int_{D_j}H(y)\dd y$. Then $\sum_j \alpha_j=c_w$ and
\[
 \begin{aligned}
 \left\|\int_{\T} H(y)f(\cdot+y)\dd y
       -\sum_j \alpha_j f(\cdot+\ell_jv)\right\|_{H^s}
 &\le\sum_j\int_{D_j}|H(y)|
     \|f(\cdot+y)-f(\cdot+\ell_jv)\|_{H^s}\dd y\\
 &\le d\|H\|_{L^1}\|\nabla f\|_{H^s}.
 \end{aligned}
\]
Choosing $d$ so that $d\|H\|_{L^1}\|\nabla f\|_{H^s}<\delta/2$ and recalling the choice
of $N$, we obtain \eqref{2.10} from \eqref{2.11}.
\end{proof}

\subsection{Approximate controllability of the velocity in small time}\label{sec:2.4}

\begin{lemma}\label{lem:pulse}
Let $u_-,B_-,u_+\in C^\infty_\sigma$, let $s\ge3$ be an integer and let $\delta>0$.
There exist constants $C,h_0>0$ such that for every $h\in(0,h_0)$ one can find controls
$g_{1,h},g_{2,h}\in C_c^\infty(0,h;\RR)$ for which the solution of \eqref{1.1}
with initial data $(u_-,B_-)$ and force $g_{1,h}F_1+g_{2,h}F_2$ satisfies
\begin{equation}\label{2.12}
 \avg{u(h)}=\avg{u_+},\qquad
 \|u(h)-u_+\|_{H^s}+\|B(h)-B_-\|_{H^s}<\delta+Ch,
\end{equation}
where $C$ and $h_0$ may depend on $u_-,B_-,u_+,s,\nu,\eta$ and $\delta$, but are independent of $h$.
For any other smooth solution $(\wt u,\wt B)$ with the same controls, set
$Y(t)=\|\wt u(t)-u(t)\|_{H^s}^2+\|\wt B(t)-B(t)\|_{H^s}^2$. Then for every $h\in(0,h_0)$,
\begin{equation}\label{2.13}
 \sqrt{Y(0)}\le\tfrac14\quad\Longrightarrow\quad
 \sup_{0\le t\le h}\sqrt{Y(t)}\le2\sqrt{Y(0)}.
\end{equation}
\end{lemma}

\begin{proof}
Write $\avg{u_+-u_-}=c_v v+c_w w$. Applying Lemma~\ref{lem:translate-density}
to $V=u_+-u_-$ with the given $s$ and $\delta$, we fix $\alpha_j$ and $\ell_j$ independently of $h$.
Choose $\psi_j\in C_c^\infty(0,1)$ with pairwise disjoint supports and $\int_0^1\psi_j=1$.
Take $\xi,\beta\in C_c^\infty(0,1)$ such that $\xi=\ell_j$ on $\supp\psi_j$ for every
$j$ and $\int_0^1\beta=1$. In terms of the rescaled time $\theta=t/h$, define
\begin{equation}\label{2.14}
 g_{1,h}(h\theta)=h^{-2}\frac{\mathrm d^2\xi}{\mathrm d\theta^2}(\theta)+h^{-1}c_v\beta(\theta),
 \qquad g_{2,h}(h\theta)=h^{-1}\sum_j \alpha_j\psi_j(\theta).
\end{equation}
Since $\xi$ vanishes near both endpoints and $\sum_j \alpha_j=c_w$, it follows from
\eqref{1.5} and \eqref{2.9} that
\[
 \avg{u(h)}=\avg{u_-}+c_v v+c_w w=\avg{u_+}.
\]

To estimate the solution, we introduce a moving frame and set
\[
 \begin{aligned}
 z(\theta,x)&=u(h\theta,x+\xi(\theta)v)-h^{-1}\frac{\mathrm d\xi}{\mathrm d\theta}(\theta)v,\\
 H(\theta,x)&=B(h\theta,x+\xi(\theta)v).
 \end{aligned}
\]
By the chain rule, the terms arising from the time-dependent translation cancel the transport
terms involving $\frac{\mathrm d\xi}{\mathrm d\theta}v$. The derivative of the last term in
$z$ cancels $h^{-1}\frac{\mathrm d^2\xi}{\mathrm d\theta^2}v$ in the rescaled momentum equation.
Since $\PP$ commutes with translations, it follows from \eqref{2.9} and \eqref{2.14} that
\begin{equation}\label{2.15}
 \left\{\begin{aligned}
 &\partial_\theta z-h\nu\Delta z+h\PP(z\cdot\nabla z-H\cdot\nabla H)
     =G,\\
 &\partial_\theta H-h\eta\Delta H+h(z\cdot\nabla H-H\cdot\nabla z)=0,\\
 &(z,H)|_{\theta=0}=(u_-,B_-),
 \end{aligned}\right.
\end{equation}
where
\[
 G(\theta,x)=c_v\beta(\theta)v+
          \sum_j \alpha_j\psi_j(\theta)\big(w+f(x+\ell_jv)\big).
\]
Here we used $\xi=\ell_j$ on $\supp\psi_j$. In particular, $G$ is smooth and independent of $h$.

To estimate $\partial_\theta z$ and $\partial_\theta H$ in $H^{s+1}$, we first bound $(z,H)$
uniformly in $\X^{s+3}$. Set $E_{s+3}=\|z\|_{H^{s+3}}^2+\|H\|_{H^{s+3}}^2$.
Each nonlinear term in \eqref{2.15} is multiplied by $h$. We repeat the estimate
\eqref{2.5} at order $s+3$ and divide by $2\sqrt{E_{s+3}+\gamma}$ for $\gamma>0$.
Integrating in time and letting $\gamma$ tend to zero, we obtain
\[
 \sqrt{E_{s+3}(\theta)}
 \le \sqrt{E_{s+3}(0)}
 +\int_0^\theta\big(C_s h E_{s+3}(\sigma)+\|G(\sigma)\|_{H^{s+3}}\big)\dd\sigma.
\]
Take $M=1+\sqrt{E_{s+3}(0)}+\int_0^1\|G(\theta)\|_{H^{s+3}}\dd\theta$.
As long as $\sqrt{E_{s+3}}\le2M$ and $0\le\theta\le1$,
\[
 \sqrt{E_{s+3}(\theta)}\le M-1+4C_s h M^2<2M
\]
for all sufficiently small $h$. By continuity, $\sqrt{E_{s+3}}\le2M$ on $[0,1]$.
In view of \eqref{2.2}, the diffusion and nonlinear terms in \eqref{2.15} are therefore
bounded by $Ch$ in $H^{s+1}$. Integrating \eqref{2.15} in time, we obtain
\begin{equation}\label{2.16}
 \sup_{0\le\theta\le1}
 \left(\left\|z(\theta)-u_--\int_0^\theta G(\sigma)\dd\sigma\right\|_{H^{s+1}}
       +\|H(\theta)-B_-\|_{H^{s+1}}\right)\le Ch.
\end{equation}
At $\theta=1$ both $\xi$ and its first derivative vanish, and
\[
 \int_0^1 G(\theta)\dd\theta
 =\avg{u_+-u_-}+\sum_j \alpha_j f(\cdot+\ell_jv).
\]
Combining \eqref{2.16} with \eqref{2.10}
proves \eqref{2.12}.

Finally, we apply the same change of variables to $(\wt u,\wt B)$. Since translations preserve
the $H^s$ norm, the squared norm of the difference in the moving frame is $Y(h\theta)$.
The forcing term $G$ is the same for both solutions. Arguing as in \eqref{2.6}
and using the uniform bound on $(z,H)$, we conclude that
\[
 \frac{\mathrm d}{\mathrm d\theta}Y(h\theta)
 \le C_s h\big(2\sqrt2 M+\sqrt{Y(h\theta)}\big)Y(h\theta).
\]
On any interval where $Y(h\theta)\le1$, Gronwall's inequality implies
$\sqrt{Y(h\theta)}\le e^{C_s h(M+1)}\sqrt{Y(0)}$.
Taking $h$ small enough that the exponential is at most two, we deduce
\eqref{2.13} by continuity.
\end{proof}

\section{Induction and diffusion for the unforced MHD system}\label{sec:3}

Let $\mathcal S_t(u_0,B_0)$ denote the solution of the unforced system \eqref{1.1}
at time $t$. To study the evolution of the magnetic field, we first allow the velocity
to be prescribed at the beginning of each interval without changing the magnetic field.
For $\wt u\in C^\infty_\sigma$, set $R_{\wt u}(u,B)=(\wt u,B)$. In Section~\ref{sec:5}
we approximate these maps by controls of the form \eqref{1.2}.

Let $X_s=\varphi_W^s$ be the flow generated by a smooth divergence-free vector field $W$,
that is, $\partial_s X_s=W(X_s)$ and $X_0=\mathrm{Id}$.
Since $\partial_s DX_s=DW(X_s)DX_s$ and $\diver W=0$, we have $\det DX_s=1$.
For a smooth volume-preserving diffeomorphism $X$ of $\T$ and a velocity field $W$ as above, set
\begin{equation}\label{3.1}
 (\mathcal T_X B)(X(x))=DX(x)B(x),\qquad
 \mathcal I_W B=\mathcal T_{X_1}B.
\end{equation}
In particular, $\beta(s)=\mathcal T_{X_s}B$ satisfies $\beta(s,X_s(x))=DX_s(x)B(x)$.
Differentiating this identity with respect to $s$, we see that $\beta$
solves the ideal induction equation
\begin{equation}\label{3.2}
 \partial_s\beta+W\cdot\nabla\beta=\beta\cdot\nabla W,\qquad \beta(0)=B.
\end{equation}
Hence $\mathcal I_W B=\beta(1)$. Taking the divergence in \eqref{3.2}, we obtain
$(\partial_s+W\cdot\nabla)\diver\beta=0$. If $\diver B=0$, then $\diver\beta=0$,
and we can write \eqref{3.2} as $\partial_s\beta=\diver(W\otimes\beta-\beta\otimes W)$.
Integration over $\T$ yields $\avg{\beta(s)}=\avg B$. Here $(v\otimes w)_{ij}=v_iw_j$ and
$(\diver G)_i=\sum_j\partial_j G_{ij}$.
For every integer $\ell\ge0$, the chain rule and the change of variables $x=X_s(y)$ imply
\begin{equation}\label{3.3}
 \|\mathcal T_{X_s}h\|_{H^\ell}\le C\|h\|_{H^\ell},\qquad |s|\le1.
\end{equation}
Indeed, the flow preserves volume, so $\|D^\gamma h(X_s^{-1}(\cdot))\|_{L^2}=\|D^\gamma h\|_{L^2}$
for $|\gamma|\le \ell$. The derivatives of $X_s$ and $X_s^{-1}=X_{-s}$ up to order $\ell+1$
are bounded in terms of $\ell$ and $\|W\|_{C^{\ell+1}}$.

\subsection{Induction by a shear flow}\label{sec:3.1}

\begin{lemma}\label{lem:free-shear}
Let $\ell\ge4$ be an integer and let $B_0\in H^\ell_\sigma$ satisfy $\|B_0\|_{H^\ell}\le R$.
Suppose that $W$ is a smooth divergence-free vector field satisfying $W\cdot\nabla W=0$.
Set $(u^\tau(t),B^\tau(t))=\mathcal S_t(\tau^{-1}W,B_0)$.
There exist constants $C,\tau_0>0$, depending only on $\ell,\nu,\eta,R$ and
$\|W\|_{H^{\ell+2}}$, such that for every $0<\tau\le\tau_0$,
\begin{align}
 \sup_{0\le s\le1}
 \big(\|\tau u^\tau(\tau s)-W\|_{H^\ell}+
              \tau\|B^\tau(\tau s)\|_{H^\ell}\big)
 &\le C\tau,\label{3.4}\\
 \sup_{0\le s\le1}
 \|B^\tau(\tau s)-\mathcal T_{\varphi_W^s}B_0\|_{H^{\ell-2}}
 &\le C\tau.\label{3.5}
\end{align}
\end{lemma}

\begin{proof}
First assume that $B_0$ is smooth. We rescale time by $t=\tau s$ and set
\[
 z(s)=\tau u^\tau(\tau s)-W,\qquad
 H(s)=\tau B^\tau(\tau s),\qquad \pi(s)=\tau^2p^\tau(\tau s).
\]
Since $W\cdot\nabla W=0$, it follows from \eqref{1.1} that
\begin{equation}\label{3.6}
 \left\{\begin{aligned}
 &\partial_s z+(W+z)\cdot\nabla z-\tau\nu\Delta z+\nabla\pi
     =H\cdot\nabla H-z\cdot\nabla W+\tau\nu\Delta W,\\
 &\partial_s H+(W+z)\cdot\nabla H-\tau\eta\Delta H
     =H\cdot\nabla z+H\cdot\nabla W,\\
 &\diver z=\diver H=0,\qquad (z,H)|_{s=0}=(0,\tau B_0).
 \end{aligned}\right.
\end{equation}
We take the $H^\ell$ inner products of the first two equations in \eqref{3.6} with $z$ and $H$,
respectively. The leading transport terms vanish since $\diver(W+z)=0$.
Since $\diver H=0$, integration by parts also yields the cancellation
\[
 (H\cdot\nabla D^\alpha H,D^\alpha z)
 +(H\cdot\nabla D^\alpha z,D^\alpha H)=0,\qquad |\alpha|\le \ell.
\]
For $Y\in\{z,H\}$, the product and commutator estimates imply
\[
 \|Y\cdot\nabla W\|_{H^\ell}+
 \sum_{|\alpha|\le \ell}\|[D^\alpha,W\cdot\nabla]Y\|_{L^2}
 \le C_\ell\|W\|_{H^{\ell+1}}\|Y\|_{H^\ell}.
\]
Set $E=\|z\|_{H^\ell}^2+\|H\|_{H^\ell}^2$. Applying \eqref{2.3} to the remaining commutators,
we obtain
\begin{align*}
 \frac{\mathrm d}{\mathrm ds}E(s)+2\tau\nu\|\nabla z\|_{H^\ell}^2+2\tau\eta\|\nabla H\|_{H^\ell}^2
 &\le CE+C_\ell E^{3/2}+2\tau\nu\|\Delta W\|_{H^\ell}\sqrt E\\
 &\le C(E+E^{3/2}+\tau^2).
\end{align*}
As long as $E\le1$ on $[0,s]\subset[0,1]$, Gronwall's inequality implies
$E(s)\le C(E(0)+\tau^2)\le C(1+R^2)\tau^2$. Choose $\tau_0$ so small that
$C(1+R^2)\tau_0^2<1/2$. By continuity, the estimate holds on $[0,1]$
for all $0<\tau\le\tau_0$, which proves \eqref{3.4}.

We now compare $B^\tau(\tau s)=H(s)/\tau$ with the solution of \eqref{3.2}.
By \eqref{3.2} and \eqref{3.6}, the difference
$e(s)=B^\tau(\tau s)-\mathcal T_{\varphi_W^s}B_0$ satisfies
\[
 \partial_s e+W\cdot\nabla e-e\cdot\nabla W
   =\eta\Delta H+\tau^{-1}(H\cdot\nabla z-z\cdot\nabla H),
 \qquad e(0)=0.
\]
It follows from Duhamel's formula and \eqref{3.3}--\eqref{3.4} that, for $0\le s\le1$,
\[
 \|e(s)\|_{H^{\ell-2}}
 \le C\int_0^s\big(\eta\|H(\theta)\|_{H^\ell}+
          \tau^{-1}\|H(\theta)\|_{H^\ell}\|z(\theta)\|_{H^\ell}\big)\dd\theta
 \le C\tau.
\]
Here we used the algebra property of $H^{\ell-2}(\T)$, since $\ell-2\ge2$,
and the Sobolev bound $\|W\|_{C^{\ell-1}}\le C_\ell\|W\|_{H^{\ell+2}}$.

For $B_0\in H^\ell_\sigma$, let $B_{0,N}$ be its Fourier truncation to $|k|\le N$.
Fix $0<\tau\le\tau_0$ and consider the strong solutions
$U_N(t)=(u_N(t),B_N(t))=\mathcal S_t(\tau^{-1}W,B_{0,N})$ and
$U(t)=\mathcal S_t(\tau^{-1}W,B_0)$ from Section~\ref{sec:2.1}.
For $(w,h)=U-U_N$, the $L^2$ estimate of Section~\ref{sec:2.1} reads
\[
 \frac{\mathrm d}{\mathrm dt}(\|w\|_{L^2}^2+\|h\|_{L^2}^2)
 \le C(\|\nabla u_N\|_{L^\infty}+\|\nabla B_N\|_{L^\infty})(\|w\|_{L^2}^2+\|h\|_{L^2}^2).
\]
Since $\|B_{0,N}\|_{H^\ell}\le R$, we deduce from \eqref{3.4} and Sobolev embedding that
\[
 \int_0^\tau(\|\nabla u_N\|_{L^\infty}+\|\nabla B_N\|_{L^\infty})\dd t
 \le C(\|W\|_{H^\ell}+\tau).
\]
Gronwall's inequality therefore implies
\[
 \sup_{0\le t\le\tau}\|U_N(t)-U(t)\|_{\X^0}\le C\|B_{0,N}-B_0\|_{L^2}.
\]
For fixed $\tau$, the sequence $(U_N)$ is bounded in $C([0,\tau];\X^\ell)$ by \eqref{3.4},
and $U$ belongs to the same space by Section~\ref{sec:2.1}. By interpolation,
\[
 \|U_N-U\|_{\X^{\ell-2}}
 \le \|U_N-U\|_{\X^0}^{2/\ell}\|U_N-U\|_{\X^\ell}^{1-2/\ell}.
\]
Thus $U_N\to U$ strongly in $C([0,\tau];\X^{\ell-2})$ and $U_N(t)\rightharpoonup U(t)$
weakly in $\X^\ell$ for each $t\in[0,\tau]$. We pass to the limit in \eqref{3.4} by weak lower
semicontinuity and in \eqref{3.5} by strong convergence and \eqref{3.3}.
\end{proof}

\subsection{Approximation of magnetic diffusion}\label{sec:3.2}

We divide $[0,\sigma]$ into equal subintervals and set the velocity equal to zero
at the beginning of each subinterval. The Lorentz force may induce a nonzero velocity
during each subinterval. We show that the resulting magnetic field converges to the solution
of the heat equation as the length of the subintervals tends to zero.

\begin{lemma}\label{lem:reset-heat}
Let $\ell\ge3$ be an integer, $\sigma>0$ and $B_0\in H^\ell_\sigma$.
Set $R=1+\|B_0\|_{H^\ell}$ and $d=\sigma/J$ for an integer $J\ge1$.
On each interval $[jd,(j+1)d]$, $0\le j<J$, use the local time $t$ and set
\[
 (u^j(t),B^j(t))=\mathcal S_t(0,B_j),\quad
 0\le t\le d,\qquad B_{j+1}=B^j(d).
\]
There exists $J_0=J_0(\ell,\nu,\eta,R,\sigma)$ such that for all $J\ge J_0$ we have
\begin{equation}\label{3.7}
 \|B^j(t)\|_{H^\ell}\le2R,\quad
 \|u^j(t)\|_{H^\ell}\le C_R\sqrt t,\quad
 \|u^j(t)\|_{H^{\ell-1}}\le C_R t
\end{equation}
for $0\le j<J$ and $0\le t\le d$. Moreover,
\begin{equation}\label{3.8}
 \|B_J-e^{\eta\sigma\Delta}B_0\|_{H^{\ell-2}}\le C_R\sigma^2/J.
\end{equation}
The constant $C_R$ depends only on $\ell,\nu,\eta,R$. The spatial means of $u^j$
and $B^j$ are $0$ and $m=\avg{B_0}$, respectively.
\end{lemma}

\begin{proof}
First assume that $B_0$ is smooth. Fix $j$ such that $\|B_j\|_{H^\ell}\le2R$.
We omit the superscript $j$ and set $Y=\|u\|_{H^\ell}^2+\|B\|_{H^\ell}^2$.
By \eqref{2.5}, $\frac{\mathrm d}{\mathrm dt}Y(t)\le C_{\ell}Y^{3/2}$.
Integrating this inequality under the condition $C_{\ell}Rd\le1/2$ yields, for $0\le t\le d$,
\[
 \sqrt{Y(t)}
 \le\frac{\sqrt{Y(0)}}{1-C_\ell t\sqrt{Y(0)}/2}\le4R.
\]
Since $u(0)=0$, Duhamel's formula for the projected momentum equation yields
\[
 u(t)=\int_0^t e^{\nu(t-s)\Delta}\PP\diver
                 (B\otimes B-u\otimes u)(s)\dd s.
\]
The heat semigroup estimates
\[
 \|e^{\nu t\Delta}\PP\diver G\|_{H^\ell}\le C(\nu t)^{-1/2}\|G\|_{H^\ell},\qquad
 \|e^{\nu t\Delta}\PP\diver G\|_{H^{\ell-1}}\le C\|G\|_{H^\ell}
\]
and the algebra property of $H^\ell$ imply
\begin{align*}
 \|u(t)\|_{H^\ell}&\le C_{\ell,\nu}\int_0^t(t-s)^{-1/2}Y(s)\dd s\le C_R\sqrt t,\\
 \|u(t)\|_{H^{\ell-1}}&\le C_\ell\int_0^tY(s)\dd s\le C_Rt.
\end{align*}

To bound $B$ uniformly in $j$, we take the $H^\ell$ inner product of the induction
equation with $B$. Integrating by parts and using the bound for $\|u(t)\|_{H^\ell}$, we obtain
\begin{align*}
 \tfrac12\frac{\mathrm d}{\mathrm dt}\|B\|_{H^\ell}^2+\eta\|\nabla B\|_{H^\ell}^2
 &\le \|u\otimes B-B\otimes u\|_{H^\ell}\|\nabla B\|_{H^\ell}\\
 &\le\tfrac\eta2\|\nabla B\|_{H^\ell}^2+C_Rt\|B\|_{H^\ell}^2.
\end{align*}
Gronwall's inequality yields $\|B(t)\|_{H^\ell}^2\le\|B_j\|_{H^\ell}^2\exp(C_Rt^2)$.
Choose $J_0$ so large that $C_{\ell}Rd\le1/2$ and $C_R\sigma d\le\log 2$ whenever
$J\ge J_0$. Since $jd^2+t^2\le Jd^2=\sigma d$, induction on $j$ yields
\[
 \|B^j(t)\|_{H^\ell}^2
 \le\|B_0\|_{H^\ell}^2\exp\{C_R(jd^2+t^2)\}
 \le2\|B_0\|_{H^\ell}^2 < (2R)^2.
\]
This justifies the assumption $\|B_j\|_{H^\ell}\le2R$ at each step and proves \eqref{3.7}.

We next estimate the error on a single subinterval. Duhamel's formula for the induction
equation, the algebra property of $H^{\ell-1}$ and \eqref{3.7} imply
\begin{align*}
 \|B_{j+1}-e^{\eta d\Delta}B_j\|_{H^{\ell-2}}
 &\le \int_0^d\|\diver(u\otimes B-B\otimes u)(t)\|_{H^{\ell-2}}\dd t\\
 &\le C_\ell\int_0^d\|u(t)\|_{H^{\ell-1}}\|B(t)\|_{H^{\ell-1}}\dd t\le C_Rd^2.
\end{align*}
Since the heat semigroup is a contraction on $H^{\ell-2}$, summing over $j$ yields
\[
 \|B_J-e^{\eta\sigma\Delta}B_0\|_{H^{\ell-2}}
 \le\sum_{j=0}^{J-1}\|B_{j+1}-e^{\eta d\Delta}B_j\|_{H^{\ell-2}}
 \le C_RJd^2=C_R\sigma^2/J.
\]
The identities for the spatial means follow from \eqref{1.4}.

For general $B_0\in H^\ell_\sigma$, fix $J\ge J_0$ and repeat the construction with the
Fourier truncation $B_{0,N}$. Denote the solutions on $[jd,(j+1)d]$ for the truncated
and original data by $U_N^j$ and $U^j$, respectively.
Since $\|B_{0,N}\|_{H^\ell}\le\|B_0\|_{H^\ell}$, the preceding bound $\|U_N^j(t)\|_{\X^\ell}\le4R$
holds uniformly in $j$ and $N$ with the same $J_0$. Applying the $L^2$ estimate for the difference
of two solutions from the proof of Lemma~\ref{lem:free-shear}, with $U_N^j$ as the reference
solution, and using $H^\ell\hookrightarrow W^{1,\infty}$, we obtain
\[
 \sup_{0\le t\le d}\|U_N^j(t)-U^j(t)\|_{\X^0}
 \le e^{C_R d}\|U_N^j(0)-U^j(0)\|_{\X^0}.
\]
At each partition point, $R_0$ sets both velocities equal to zero and leaves the magnetic fields
unchanged. Thus $R_0$ does not increase the distance in $\X^0$. Iterating the estimate yields
\[
 \max_{0\le j<J}\sup_{0\le t\le d}
 \|U_N^j(t)-U^j(t)\|_{\X^0}
 \le e^{C_R Jd}\|B_{0,N}-B_0\|_{L^2}
 =e^{C_R\sigma}\|B_{0,N}-B_0\|_{L^2}.
\]
For fixed $J$, each $U^j$ belongs to $C([0,d];\X^\ell)$ by Section~\ref{sec:2.1}.
As in the proof of Lemma~\ref{lem:free-shear}, interpolation yields strong convergence in
$C([0,d];\X^{\ell-2})$, and the uniform bound implies weak convergence in $\X^\ell$ at each time.
Weak lower semicontinuity yields \eqref{3.7}. Both the terminal magnetic fields and
$e^{\eta\sigma\Delta}B_{0,N}$ converge strongly in $H^{\ell-2}$, so \eqref{3.8} follows by passing to the limit.
\end{proof}

\subsection{Approximation of the ideal induction equation by shear flows}\label{sec:3.3}

\begin{lemma}\label{lem:fourier-shear-approximation}
Let $W$ be a smooth divergence-free vector field with $\avg W=0$.
For every integer $k\ge1$ and every $\delta>0$, there exist integers $L,J\ge1$ and shear fields
\[
 W^{(j)}(x)=p_j^\perp\big(\alpha_j\cos(p_j\cdot x)+\beta_j\sin(p_j\cdot x)\big),
 \qquad p_j\in\Z^2\setminus\{0\},\quad 1\le j\le L,
\]
with the following property. Let $S$ be the map obtained by applying the flows of
$W^{(1)},\ldots,W^{(L)}$ successively for time $1/J$ each and repeating this sequence $J$ times in total.
Then
\begin{equation}\label{3.9}
 \|S-\varphi_W^1\|_{C^k}+\|S^{-1}-\varphi_W^{-1}\|_{C^k}<\delta.
\end{equation}
Here $\alpha_j,\beta_j\in\RR$, $p_j^\perp=(-(p_j)_2,(p_j)_1)$ and
$\varphi_W^{-1}$ is the flow at time $-1$. We lift the flows to $\RR^2$ with initial value
$\mathrm{Id}$ and take the $C^k$ norms of the resulting periodic differences.
\end{lemma}

\begin{proof}
Let $V$ be the Fourier truncation of $W$ to $|p|\le K$. Since $W$ is smooth,
$V\to W$ in $C^{k+1}$ as $K\to\infty$.
We have $\wh W(0)=0$, $p\cdot\wh W(p)=0$ and $\wh W(-p)=\overline{\wh W(p)}$.
Grouping the terms with frequencies $p$ and $-p$, we obtain
\begin{equation}\label{3.10}
 V(x)=\sum_{j=1}^L p_j^\perp
       \big(\alpha_j\cos(p_j\cdot x)+\beta_j\sin(p_j\cdot x)\big)=\sum_{j=1}^L W^{(j)}(x).
\end{equation}
As $p_j\cdot x$ is constant along the trajectories of $W^{(j)}$,
\begin{equation}\label{3.11}
 W^{(j)}\cdot\nabla W^{(j)}=0,\qquad \varphi_{W^{(j)}}^t(x)=x+tW^{(j)}(x).
\end{equation}

We recall two estimates for flow maps. Let $\ell\ge0$ be an integer and let $g\in C^{\ell+1}$
be periodic. For lifts $X,Y$ with $X-\mathrm{Id}$ and $Y-\mathrm{Id}$ bounded in $C^\ell$,
we write $g(X)$ for $x\mapsto g(X(x))$. By the chain rule,
\begin{equation}\label{3.12}
 \begin{aligned}
 \|g(X)\|_{C^\ell}&\le C\|g\|_{C^\ell},\\
 \|g(X)-g(Y)\|_{C^\ell}
 &\le C\|g\|_{C^{\ell+1}}\|X-Y\|_{C^\ell}.
 \end{aligned}
\end{equation}
For the second estimate, we use the product and chain rules in the identity
$g(X)-g(Y)=\int_0^1Dg(Y+\theta(X-Y))(X-Y)\dd\theta$.

For $\ell\ge1$, let $X(t)$ be the flow generated by a velocity $v$ that is piecewise
continuous in time with values in $C^\ell$. Then $\sup_{0\le t\le\sigma}\|X(t)-\mathrm{Id}\|_{C^\ell}$
is bounded in terms of $\ell$ and $\int_0^\sigma\|v(t)\|_{C^\ell}\dd t$.
Indeed, integrating the equations for $X$ and $DX$ yields the estimate for $\ell=1$.
For $2\le n\le\ell$, the chain rule and the bounds on derivatives of order at most $n-1$ imply
\[
 \|\partial_t D^nX\|_{L^\infty}
 \le \|Dv\|_{L^\infty}\|D^nX\|_{L^\infty}+C\|v\|_{C^n},
\]
and the assertion follows by induction and Gronwall's inequality.

Applying \eqref{3.12} to the integral equations
for $\varphi_V^t$ and $\varphi_W^t$ and using Gronwall's inequality,
we obtain
\[
 \sup_{|t|\le1}\|\varphi_V^t-\varphi_W^t\|_{C^k}
 \le C\|V-W\|_{C^k}.
\]
The constant $C$ is independent of $K$ since $V$ is uniformly bounded in $C^{k+1}$.
For negative times we apply the same argument to $-V$ and $-W$. Fix $K$ so large that
the right-hand side is less than $\delta/4$.

Set $d=1/J$. Define $P_0(x)=x$ and $P_j(x)=\varphi_{W^{(j)}}^d(P_{j-1}(x))$ for $1\le j\le L$.
Thus $S=P_L^J$, where the exponent denotes iteration.
In what follows, the constants may depend on $W^{(1)},\ldots,W^{(L)}$.
The flow equation implies $\|\varphi_V^t-\mathrm{Id}\|_{C^k}\le Ct$ for $0\le t\le1$.
By \eqref{3.11}, $P_j(x)=P_{j-1}(x)+d W^{(j)}(P_{j-1}(x))$. Hence
$\|P_j-\mathrm{Id}\|_{C^k}\le Cd$ for $1\le j\le L$. Using \eqref{3.12}, we obtain
\begin{equation}\label{3.13}
 \begin{aligned}
 \|\varphi_V^d-\mathrm{Id}-dV\|_{C^k}
 &\le\int_0^d\|V(\varphi_V^t)-V\|_{C^k}\dd t\le Cd^2,\\
 \|P_L-\mathrm{Id}-dV\|_{C^k}
 &\le d\sum_{j=1}^L\|W^{(j)}(P_{j-1})-W^{(j)}\|_{C^k}\le Cd^2.
 \end{aligned}
\end{equation}

For $0\le i\le J$, the time integral of the $C^k$ norm of the velocity generating $P_L^i$
is at most $\sum_{j=1}^L\|W^{(j)}\|_{C^k}$.
The flow estimate above therefore bounds $P_L^i-\mathrm{Id}$ in $C^k$ uniformly in $i$ and $J$.
Since $G=P_L-\varphi_V^d$ is periodic, \eqref{3.12} and \eqref{3.13} imply, for $1\le i\le J$,
\[
 \|P_L^i-\varphi_V^d(P_L^{i-1})\|_{C^k}
 =\|G(P_L^{i-1})\|_{C^k}\le C\|G\|_{C^k}\le Cd^2.
\]
Here $C$ is independent of $i$ and $J$. To sum these errors, set
$Y_i(x)=\varphi_V^{1-id}(P_L^i(x))$. By the flow property, $Y_0=\varphi_V^1$, $Y_J=P_L^J$ and
\[
 Y_{i-1}(x)=\varphi_V^{1-id}\big(\varphi_V^d(P_L^{i-1}(x))\big),\qquad 1\le i\le J.
\]
Applying \eqref{3.12} to the periodic map $\varphi_V^{1-id}-\mathrm{Id}$ and summing over $i$, we obtain
\[
 \|P_L^J-\varphi_V^1\|_{C^k}
 \le \sum_{i=1}^J\|Y_i-Y_{i-1}\|_{C^k}
 \le C\sum_{i=1}^J\|P_L^i-\varphi_V^d(P_L^{i-1})\|_{C^k}
 \le CJd^2=C/J.
\]
Here we used the uniform $C^{k+1}$ bound for $\varphi_V^t-\mathrm{Id}$ on $[0,1]$.
Applying the same argument to $-W^{(L)},\ldots,-W^{(1)}$ in this order yields
$\|P_L^{-J}-\varphi_V^{-1}\|_{C^k}\le C/J$.
Combining these two estimates with the choice of $K$ proves \eqref{3.9} for sufficiently large $J$.
\end{proof}

\begin{corollary}\label{cor:magnetic-flow-approximation}
Let $B,W$ be smooth divergence-free vector fields with $\avg W=0$.
For every integer $r\ge0$ and every $\eps>0$, there exists a finite composition $S$
of shear flows as in Lemma~\ref{lem:fourier-shear-approximation} such that
$\|\mathcal T_S B-\mathcal I_W B\|_{H^r}<\eps$.
\end{corollary}

\begin{proof}
Let $X,Y$ be volume-preserving lifts such that $X-\mathrm{Id}$, $Y-\mathrm{Id}$,
$X^{-1}-\mathrm{Id}$ and $Y^{-1}-\mathrm{Id}$ are bounded in $C^{r+2}$.
Setting $y=X^{-1}(x)$ and $z=Y^{-1}(x)$ in \eqref{3.1}, we obtain
\[
 (\mathcal T_X B)(x)-(\mathcal T_Y B)(x)=(DX(y)-DY(y))B(y)+DY(y)B(y)-DY(z)B(z).
\]
We estimate the right-hand side in $C^r$ using \eqref{3.12} and then use the embedding
$C^r(\T)\hookrightarrow H^r(\T)$ to deduce
\begin{equation}\label{3.14}
 \|\mathcal T_X B-\mathcal T_Y B\|_{H^r}\le C\|B\|_{C^{r+1}}
    \big(\|X-Y\|_{C^{r+1}}+\|X^{-1}-Y^{-1}\|_{C^r}\big).
\end{equation}
We now apply Lemma~\ref{lem:fourier-shear-approximation} with $k=r+2$.
For $X=S$, $Y=\varphi_W^1$ and $\delta\le1$, the bounds in \eqref{3.9}
ensure that $C$ in \eqref{3.14} is independent of $\delta$.
The conclusion follows by choosing $\delta$ sufficiently small.
\end{proof}

\begin{proposition}\label{prop:physical-general-flow}
Let $B_-,W,u_+$ be smooth divergence-free vector fields with $\avg W=\avg{u_+}=0$.
For every integer $r\ge0$ and all $\eps,T_*>0$, there exists a finite composition
of the maps $R_{\wt u}$ and $\mathcal S_t$ that takes any initial state with magnetic field
$B_-$ to a state $(u_+,B_+)$ satisfying
\[
 \|B_+-\mathcal I_W B_-\|_{H^r}<\eps.
\]
The total length of the unforced intervals is less than $T_*$.
\end{proposition}

\begin{proof}
By Corollary~\ref{cor:magnetic-flow-approximation}, we can choose shear fields
$V^{(1)},\ldots,V^{(P)}$ such that
\[
 \|\mathcal I_{V^{(P)}}\cdots\mathcal I_{V^{(1)}}B_- - \mathcal I_W B_-\|_{H^r}
 <\eps/2.
\]
Indeed, $\varphi_{W^{(j)}}^{1/J}=\varphi_{W^{(j)}/J}^1$, and the chain rule implies
$\mathcal T_Z B=\mathcal T_X(\mathcal T_Y B)$ for $Z(x)=X(Y(x))$. If the composition of the shear flows is the identity,
it suffices to apply $R_{u_+}$.

Set $B^{(0)}=B_-$. At the beginning of the $j$th interval, $1\le j\le P$, we prescribe
the velocity $V^{(j)}/\tau$ by applying $R_{V^{(j)}/\tau}$. Let $B^{(j)}$ be the magnetic component
of $\mathcal S_\tau(V^{(j)}/\tau,B^{(j-1)})$.

Take $\ell=\max\{4,r+2\}$. We first obtain a uniform $H^\ell$ bound for $B^{(j)}$ for small $\tau$. Set $R^{(0)}=1+\|B_-\|_{H^\ell}$.
For $j=1,\ldots,P$, let $C_j,\tau_j$ be the constants in Lemma~\ref{lem:free-shear}
with $R=R^{(j-1)}$ and $W=V^{(j)}$, and set $R^{(j)}=1+C_j$.
Since $P$ is fixed, we may take $0<\tau\le\min_j\tau_j$. By induction, \eqref{3.4}
yields $\|B^{(j)}\|_{H^\ell}\le R^{(j)}$ for every $j$. We use the weaker $H^{\ell-2}$ norm
only to estimate the error in approximating the solution of the ideal induction equation.
Since $r\le\ell-2$, it follows from \eqref{3.5} that
\[
 \|B^{(j)}-\mathcal I_{V^{(j)}}B^{(j-1)}\|_{H^r}\le C\tau,\qquad 1\le j\le P,
\]
where $C$ is independent of $\tau$. By linearity and \eqref{3.3}, the total error satisfies
\begin{align*}
 \|B^{(P)}-\mathcal I_{V^{(P)}}\cdots\mathcal I_{V^{(1)}}B_-\|_{H^r}
 &\le C\sum_{j=1}^P\|B^{(j)}-\mathcal I_{V^{(j)}}B^{(j-1)}\|_{H^r}\\
 &\le C\tau.
\end{align*}
Choose $\tau$ so small that $C\tau<\eps/2$ and $P\tau<T_*$.
The triangle inequality then yields the required bound for $B_+=B^{(P)}$.
Finally, applying $R_{u_+}$ sets the terminal velocity equal to $u_+$ without changing $B_+$.
\end{proof}

\section{Decay and generation of magnetic fluctuations}\label{sec:4}

\subsection{The magnetic potential}\label{sec:4.1}

Let $r\ge0$ and $B\in H^r_\sigma$. Set $m=\avg B$ and $k^\perp=(-k_2,k_1)$,
where we use the convention $\nabla^\perp=(-\partial_2,\partial_1)$.
Since $k\cdot\wh B(k)=0$, there exists a unique scalar potential
$\phi\in H^{r+1}(\T)$ satisfying
\[
 B=m+\nabla^\perp \phi,\qquad \avg{\phi}=0,\qquad
 \wh{\phi}(k)=\frac{k^\perp\cdot\wh B(k)}{i|k|^2}\quad(k\ne0).
\]
By Parseval's identity,
\[
 \|B-m\|_{H^r}^2=\sum_{k\ne0}(1+|k|^2)^r|k|^2|\wh{\phi}(k)|^2,
 \qquad
 \|B-m\|_{H^r}\le\|\phi\|_{H^{r+1}}\le\sqrt2\,\|B-m\|_{H^r}.
\]
For any smooth solution of \eqref{1.1}, the spatial mean $m$ of $B$ is
constant in time by \eqref{1.4}. Writing $u=(u^{(1)},u^{(2)})$ and
using $\diver u=0$, we obtain
\[
 (u\cdot\nabla)B-(B\cdot\nabla)u
 =\nabla^\perp\big(u\cdot\nabla \phi-m_1u^{(2)}+m_2u^{(1)}\big).
\]
Substitution into the induction equation determines the equation for $\phi$
up to a function of time. Taking the spatial average and using
$\avg{\phi}=\avg{u\cdot\nabla \phi}=0$, we obtain
\begin{equation}\label{4.1}
 \partial_t\phi+u\cdot\nabla \phi-\eta\Delta \phi
 =m_1(u^{(2)}-\avg{u^{(2)}})-m_2(u^{(1)}-\avg{u^{(1)}}).
\end{equation}
If $m=0$, we test \eqref{4.1} against $\phi$ and use Poincar\'e's inequality to obtain
\begin{equation}\label{4.2}
 \frac12\frac{\mathrm d}{\mathrm dt}\|\phi(t)\|_{L^2}^2+\eta\|\nabla \phi(t)\|_{L^2}^2=0,
 \qquad \|\phi(t)\|_{L^2}\le e^{-\eta t}\|\phi(0)\|_{L^2}.
\end{equation}

For fixed $m$, let $W=(W_1,W_2)$ be a smooth divergence-free vector field of zero mean. We denote by $\mathcal U_W\phi_0$ the value at $\theta=1$ of the solution of
\begin{equation}\label{4.3}
 \partial_\theta \phi+W\cdot\nabla \phi=m_1W_2-m_2W_1,\qquad \phi(0)=\phi_0.
\end{equation}
Since the flow of $W$ preserves area, the method of characteristics
defines $\mathcal U_W$ on $L^2(\T)$. The source term has zero mean, so
$\avg{\mathcal U_W\phi_0}=\avg{\phi_0}$. For smooth $\phi_0$,
applying $\nabla^\perp$ to \eqref{4.3} and using uniqueness for
\eqref{3.2}, we obtain
\[
 \mathcal I_W(m+\nabla^\perp \phi_0)=m+\nabla^\perp\mathcal U_W\phi_0.
\]
For $\lambda,\mu\in\RR$ and positive integers $N,M$, denote by
$\mathcal V_{\lambda,N}$ and $\mathcal H_{\mu,M}$ the operators
$\mathcal U_W$ associated with the vertical shear $(0,\lambda\sin(Nx_1))$
and the horizontal shear $(\mu\sin(Mx_2),0)$, respectively.
Integration along characteristics yields
\begin{align}
 \mathcal V_{\lambda,N}\phi(x)
  &=\phi(x_1,x_2-\lambda\sin(Nx_1))+m_1\lambda\sin(Nx_1),
       \label{4.4}\\
 \mathcal H_{\mu,M}\phi(x)
  &=\phi(x_1-\mu\sin(Mx_2),x_2)-m_2\mu\sin(Mx_2).
       \label{4.5}
\end{align}
Both affine operators preserve $L^2$ distances. Indeed, the source terms cancel
upon taking differences, and both changes of variables preserve area.

The heat semigroup commutes with spatial derivatives and preserves constants. Hence
$e^{\eta t\Delta}(m+\nabla^\perp \phi)=m+\nabla^\perp e^{\eta t\Delta}\phi$. For $t>0$ and $s\ge0$,
set $K_s(t)=\sup_{k\in\Z^2}(1+|k|^2)^{s/2}e^{-\eta t|k|^2}$.
For $f\in L^2(\T)$ and $L\ge0$, the Fourier representation of the heat semigroup
yields the smoothing estimates
\begin{align}
 \|e^{\eta t\Delta}f\|_{H^s}&\le K_s(t)\|f\|_{L^2},
                     \label{4.6}\\
 \|e^{\eta t\Delta}f\|_{H^s}&\le K_s(t/2)e^{-\eta tL^2/2}\|f\|_{L^2}
 \quad\text{if }\wh f(k)=0\text{ for }|k|<L.
                     \label{4.7}
\end{align}

\subsection{Reduction to the mean magnetic field}\label{sec:4.2}

We choose a vertical shear flow so that, after diffusion, the resulting
potential is close in $L^2$ to a function of $x_1$ alone. A horizontal
shear flow followed by diffusion then makes the potential arbitrarily
small in $H^s$. Both diffusion times can be prescribed in advance.

\begin{lemma}\label{lem:two-shears}
Let $m\in\RR^2$ and let $\phi\in L^2(\T)$ be real-valued with $\avg{\phi}=0$.
For any $t_1,t_2>0$, $s\ge0$ and $\eps>0$, there exist
$\lambda,\mu>0$ and positive integers $N,M$ such that
\begin{equation}\label{4.8}
 \|e^{\eta t_2\Delta}\mathcal H_{\mu,M}e^{\eta t_1\Delta}\mathcal V_{\lambda,N}\phi\|_{H^s}<\eps.
\end{equation}
\end{lemma}

\begin{proof}
By density, we can choose a real-valued trigonometric polynomial $p$ of zero mean such that
\[
 p(x)=\sum_{|k|,|\ell|\le K}p_{k\ell}e^{i(kx_1+\ell x_2)},\qquad
 K_s(t_2)\|\phi-p\|_{L^2}<\eps/3,
\]
where $K\ge1$. For $z\in\RR$, let $c_n(z)$ denote the $n$th Fourier coefficient of
$e^{-iz\sin\theta}$. By definition and Parseval's identity,
\[
 c_n(z)=\frac1{2\pi}\int_0^{2\pi}e^{-iz\sin\theta-in\theta}\dd\theta,
 \qquad \sum_{n\in\Z}|c_n(z)|^2=1.
\]
We first prove the decay estimate
\begin{equation}\label{4.9}
 |c_0(z)|\le C_0(1+|z|)^{-1/2}.
\end{equation}
The change of variables $y=\sin\theta$ on each interval of monotonicity yields
\[
 c_0(z)=\frac1\pi\int_{-1}^1\frac{e^{-izy}}{\sqrt{1-y^2}}\dd y.
\]
For $|z|\ge2$, let $d=|z|^{-1}$. The integral over $1-d<|y|<1$
is bounded in absolute value by $4\sqrt d$. On the remaining interval,
we integrate by parts to obtain
\[
 \left|\int_{-1+d}^{1-d}\frac{e^{-izy}}{\sqrt{1-y^2}}\dd y\right|
 \le\frac1{|z|}\left(\frac2{\sqrt{2d-d^2}}+
      \int_{-1+d}^{1-d}\frac{|y|}{(1-y^2)^{3/2}}\dd y\right)
 \le\frac4{|z|\sqrt d}.
\]
Together with $|c_0(z)|\le1$, this proves \eqref{4.9}.

We now apply \eqref{4.4} to $p$. Under the vertical shear flow,
each Fourier mode becomes
\[
 e^{ikx_1+i\ell(x_2-\lambda\sin(Nx_1))}
 =\sum_{n\in\Z}c_n(\ell\lambda)e^{i((k+nN)x_1+\ell x_2)}.
\]
For $N>2K$, distinct triples $(k,\ell,n)$ yield distinct frequencies
$(k+nN,\ell)$. Indeed, $k+nN=\wt k+\wt n N$ and $|k-\wt k|\le2K<N$
imply $k=\wt k$ and $n=\wt n$. The modes with $n\ne0$ satisfy
$|k+nN|\ge N-K$. By orthogonality, the squared $L^2$ norm of their sum is
\[
 \sum_{k,\ell}|p_{k\ell}|^2\sum_{n\ne0}|c_n(\ell\lambda)|^2\le\|p\|_{L^2}^2.
\]
The shear leaves the modes with $\ell=0$ unchanged. After diffusion, their sum is
\[
 q(x_1)=\sum_{|k|\le K}e^{-\eta t_1 k^2}p_{k0}e^{ikx_1}.
\]
It remains to estimate the modes with $n=0$, $\ell\ne0$, the modes with
$n\ne0$, and the source term in \eqref{4.4}. Applying Parseval's identity
to each sum and then the triangle inequality, we obtain
\begin{align}
 \|e^{\eta t_1\Delta}\mathcal V_{\lambda,N}p-q\|_{L^2}
 &\le \max_{1\le|\ell|\le K}|c_0(\ell\lambda)|\,\|p\|_{L^2}
       +e^{-\eta t_1(N-K)^2}\|p\|_{L^2}\notag\\
 &\quad+\frac{|m_1|\lambda}{\sqrt2}e^{-\eta t_1N^2}.
 \label{4.10}
\end{align}

Since $p_{00}=0$, only the frequencies $1\le |k|\le K$ occur in $q$.
For the horizontal shear flow, we have
\[
 e^{ik(x_1-\mu\sin(Mx_2))}
 =\sum_{n\in\Z}c_n(k\mu)e^{i(kx_1+nMx_2)}.
\]
The frequencies $(k,nM)$ are distinct and satisfy $|nM|\ge M$ for $n\ne0$.
Thus the sum of the modes with $n\ne0$ in the transported function has
$L^2$ norm at most $\|q\|_{L^2}$. By \eqref{4.5} and \eqref{4.7},
\begin{align}
 \|e^{\eta t_2\Delta}\mathcal H_{\mu,M}q\|_{H^s}
 &\le \max_{1\le|k|\le K}|c_0(k\mu)|\,\|q\|_{H^s}
      +K_s(t_2/2)e^{-\eta t_2M^2/2}\|q\|_{L^2} \notag\\
 &\quad+\frac{|m_2|\mu}{\sqrt2}(1+M^2)^{s/2}e^{-\eta t_2M^2}.
 \label{4.11}
\end{align}
Since $\mathcal V_{\lambda,N}$ and $\mathcal H_{\mu,M}$ preserve $L^2$
distances and $e^{\eta t_1\Delta}$ is a contraction on $L^2$, it follows from
\eqref{4.6} that
\begin{align}
 &\|e^{\eta t_2\Delta}\mathcal H_{\mu,M}e^{\eta t_1\Delta}\mathcal V_{\lambda,N}\phi\|_{H^s} \notag\\
 &\quad\le K_s(t_2)\|\phi-p\|_{L^2}
      +K_s(t_2)\|e^{\eta t_1\Delta}\mathcal V_{\lambda,N}p-q\|_{L^2}
      +\|e^{\eta t_2\Delta}\mathcal H_{\mu,M}q\|_{H^s}.
 \label{4.12}
\end{align}
The first term is less than $\eps/3$ by the choice of $p$. In
\eqref{4.10}, the first term tends to zero as $\lambda\to\infty$
by \eqref{4.9}. For fixed $\lambda$, the other two tend to zero as
$N\to\infty$. We may therefore choose $\lambda$ and then $N>2K$
so that the second term in \eqref{4.12} is less than $\eps/3$.
Since $q$ is independent of $\lambda$ and $N$, the same argument
applied to \eqref{4.11} allows us to choose $\mu$ and then $M$
so that the last term in \eqref{4.12} is less than $\eps/3$.
This proves \eqref{4.8}.
\end{proof}

\subsection{Approximation of a prescribed magnetic field}\label{sec:4.3}

Suppose that $m\ne0$. Starting from the constant field $m$, we use the
source term in \eqref{4.3} to generate a nonzero magnetic potential.
A shear flow produces the desired modes in one coordinate direction
together with a single high-frequency mode. By transporting this mode
with a second velocity field, we recover the remaining low frequencies.
Diffusion then damps the high frequencies.

\begin{lemma}\label{lem:magnetic-generation}
Let $m\in\RR^2\setminus\{0\}$, $t>0$ and $s\ge0$. For every real-valued
$\phi_*\in H^s(\T)$ with $\avg{\phi_*}=0$ and every $\eps>0$, there
exist two divergence-free vector fields $V,W$ of zero mean with real trigonometric
polynomial components such that
\begin{equation}\label{4.13}
 \|e^{\eta t\Delta}\mathcal U_W\big(\mathcal U_V(0)\big)-\phi_*\|_{H^s}<\eps.
\end{equation}
Moreover, $V$ can be chosen to be a shear flow.
\end{lemma}

\begin{proof}
Suppose first that $m_1\ne0$. Choose $K\ge1$ such that the Fourier
truncation $p$ of $\phi_*$ to $|k_1|,|k_2|\le K$ satisfies
$\|p-\phi_*\|_{H^s}<\eps/2$. To compensate for diffusion over the fixed
time interval of length $t$, set
\begin{equation}\label{4.14}
 p_0(x)=\sum_{|k_1|,|k_2|\le K}
     e^{\eta t|k|^2}\wh p(k)e^{ik\cdot x},
\end{equation}
so that $e^{\eta t\Delta}p_0=p$ and $\avg{p_0}=0$. To separate the modes independent of $x_2$, write
\begin{equation}\label{4.15}
 q(x_1)=\frac1{2\pi}\int_0^{2\pi}p_0(x_1,y)\dd y,\qquad
 g=p_0-q,\qquad
 G(x)=\sum_{k_2\ne0}\frac{\wh g(k)}{ik_2}e^{ik\cdot x}.
\end{equation}
Then $p_0=q+g$ and $\avg q=0$. Since $\wh g(k_1,0)=0$ for all $k_1$,
$G$ is a real-valued trigonometric polynomial satisfying $\partial_2G=g$.
In what follows, $C$ denotes a positive constant that may change from line
to line and depends only on $p_0$ and $m$. In particular, $C$ is independent
of $\lambda$ and $N$.

For $\lambda\ge1$ and an integer $N>2K$, take
\begin{equation}\label{4.16}
 Q(x_1)=q(x_1)+\lambda\sin(Nx_1),\qquad
 V=(0,Q/m_1),\qquad
 W=\nabla^\perp\!\left(\frac{2G(x)\cos(Nx_1)}{\lambda N}\right).
\end{equation}
Both $V$ and $W$ are divergence-free and have zero mean. Since
$V\cdot\nabla Q=0$ and $m_1V_2-m_2V_1=Q$, the solution of \eqref{4.3}
with velocity $V$ and zero initial data is $\theta Q$. Hence
$\mathcal U_V(0)=Q$. The components of $W$ are
\begin{equation}\label{4.17}
 W_1=-\frac{2g}{\lambda N}\cos(Nx_1),\qquad
 W_2=\frac{2}{\lambda}\left(\frac{\partial_1G}{N}\cos(Nx_1)-G\sin(Nx_1)\right),
\end{equation}
and therefore
\begin{equation}\label{4.18}
 N\|W_1\|_{L^\infty}+\|W_2\|_{L^\infty}\le \frac{C}{\lambda}.
\end{equation}
The choice of $W_1$ ensures that the transport of the oscillatory part of $Q$ produces $g$. Indeed,
\[
 -W_1\,\lambda N\cos(Nx_1)=2g\cos^2(Nx_1)=g+g\cos(2Nx_1).
\]
All Fourier modes of $g\cos(2Nx_1)$ satisfy $|k_1|\ge 2N-K>K$, whereas those of $g$
satisfy $|k_1|\le K$. Thus the projection of $-\lambda N W_1\cos(Nx_1)$ onto the modes
with $|k_1|\le K$ is exactly $g=p_0-q$.

Let $\phi$ solve \eqref{4.3} with velocity $W$ and initial datum $Q$. Define the remainder
\[
 d(\theta,x)=\phi(\theta,x)-Q(x_1)-\theta g(x)(1+\cos(2Nx_1)).
\]
Since $Q$ depends only on $x_1$, we have
\[
 \begin{aligned}
 W\cdot\nabla Q
 &=W_1\partial_1q+W_1\lambda N\cos(Nx_1)\\
 &=W_1\partial_1q-g(x)(1+\cos(2Nx_1)).
 \end{aligned}
\]
Substituting the expression for $\phi$ into \eqref{4.3}, we see that
the term $-g(x)(1+\cos(2Nx_1))$ in $W\cdot\nabla Q$ cancels the time derivative of
$\theta g(x)(1+\cos(2Nx_1))$. Thus the remainder satisfies
\begin{equation}\label{4.19}
 \begin{aligned}
 \partial_\theta d+W\cdot\nabla d
 &= m_1W_2-(m_2+\partial_1 q)W_1
    -\theta W\cdot\nabla\big[g(1+\cos(2Nx_1))\big],\\
 d(0)&=0.
 \end{aligned}
\end{equation}
Differentiating $\cos(2Nx_1)$ introduces a factor of $N$ only in the
term involving $W_1$. Hence \eqref{4.18} yields
\begin{align}
 \big\|W\cdot\nabla\big[g(1+\cos(2Nx_1))\big]\big\|_{L^2}
 &\le 2\|W_1\|_{L^\infty}\big(\|\partial_1g\|_{L^2}+N\|g\|_{L^2}\big)
     \notag\\
 &\quad+2\|W_2\|_{L^\infty}\|\partial_2g\|_{L^2}
 \le \frac{C}{\lambda}.
 \label{4.20}
\end{align}
Taking the $L^2$ inner product of \eqref{4.19} with $d$, we see that
the transport term vanishes since $\diver W=0$. We divide the resulting
energy inequality by $(\|d\|_{L^2}^2+\delta^2)^{1/2}$, integrate in $\theta$
and let $\delta\downarrow0$. By \eqref{4.18} and \eqref{4.20},
\begin{equation}\label{4.21}
 \sup_{0\le\theta\le1}\|d(\theta)\|_{L^2}
 \le |m_1|\|W_2\|_{L^2}+(|m_2|+\|\partial_1 q\|_{L^\infty})\|W_1\|_{L^2}
     +\frac{C}{\lambda}
 \le \frac{C}{\lambda}.
\end{equation}
At $\theta=1$, the identity $p_0=q+g$ yields
\[
 \mathcal U_W\big(\mathcal U_V(0)\big)=p_0+\lambda\sin(Nx_1)+g\cos(2Nx_1)+d(1).
\]
Since $e^{\eta t\Delta}p_0=p$, we deduce from \eqref{4.6}, \eqref{4.7} and \eqref{4.21} that
\begin{align}
 \|e^{\eta t\Delta}\mathcal U_W\big(\mathcal U_V(0)\big)-p\|_{H^s}
 &\le \frac{\lambda}{\sqrt2}(1+N^2)^{s/2}e^{-\eta tN^2}\notag\\
 &\quad+K_s(t/2)e^{-\eta t(2N-K)^2/2}\|g\|_{L^2}
       +\frac{C K_s(t)}{\lambda}.
 \label{4.22}
\end{align}
The smoothing effect of the heat semigroup allows us to estimate $d(1)$
in $L^2$ alone. Indeed, for fixed $t>0$, \eqref{4.6} yields
\[
 \|e^{\eta t\Delta}d(1)\|_{H^s}\le K_s(t)\|d(1)\|_{L^2}\le \frac{C K_s(t)}{\lambda}.
\]
This bound is uniform in $N$. In fact, $g$ and $q$ are fixed, and
the only factor of $N$ in \eqref{4.20} occurs in $N\|W_1\|_{L^\infty}$,
which is bounded by \eqref{4.18}. No estimates on higher derivatives
of $W$ are needed. We first choose $\lambda$ large enough that
the last term in \eqref{4.22} is less than $\eps/6$. Keeping $\lambda$
fixed, we then choose $N>2K$ so that the first two terms sum to less
than $\eps/3$. Together with $\|p-\phi_*\|_{H^s}<\eps/2$, this proves \eqref{4.13}.

If $m_1=0$, the rotation $(x_1,x_2)\mapsto(x_2,-x_1)$ maps $m$ to
$(m_2,0)$ with $m_2\ne0$. The Laplacian is invariant under this
rotation, as is $m_1W_2-m_2W_1$ when both vectors are rotated.
We apply the preceding construction in the rotated coordinates and
then rotate back. The rotation preserves zero spatial means and Sobolev
norms and maps shear flows to shear flows.
\end{proof}

For a fixed velocity, the difference of two solutions of \eqref{4.3}
satisfies the homogeneous transport equation. Its $L^2$ norm is
therefore conserved. Thus, for the same $V$ and $W$, \eqref{4.13}
and \eqref{4.6} imply that for every $h\in L^2(\T)$ with $\avg h=0$,
\begin{equation}\label{4.23}
 \|e^{\eta t\Delta}\mathcal U_W\big(\mathcal U_V(h)\big)-\phi_*\|_{H^s}
 <K_s(t)\|h\|_{L^2}+\eps.
\end{equation}
Returning to the magnetic field, let $B_1=m+\nabla^\perp \phi_*\in H^r_\sigma$
with $\avg{\phi_*}=0$. Applying Lemma~\ref{lem:magnetic-generation}
with $s=r+1$ and using $\|\nabla^\perp h\|_{H^r}\le\|h\|_{H^{r+1}}$, we obtain
\[
 \|e^{\eta t\Delta}\mathcal I_W\mathcal I_V m-B_1\|_{H^r}<\eps.
\]
The two initial magnetic fields $m$ and $\mathcal I_V m$ are smooth,
and the velocities in \eqref{4.16} are trigonometric polynomials.
We may therefore apply Proposition~\ref{prop:physical-general-flow}
to each induction equation at any integer Sobolev order at least $r$,
even if the target field belongs only to $H^r_\sigma$.

\subsection{A lower bound on the control cost}\label{sec:4.4}

\begin{proof}[Proof of Proposition~\ref{prop:cost}]
Set $u_{\mathrm{osc}}=u-\avg u$ and $H=B-m$. Both fields have zero spatial mean and
vanish at $t=0$. Subtracting the spatial averages from the two equations
in \eqref{1.1} and using \eqref{1.4}, we obtain
\[
 \begin{cases}
 \partial_t u_{\mathrm{osc}}-\nu\Delta u_{\mathrm{osc}}+u\cdot\nabla u_{\mathrm{osc}}+\nabla p
    =(m+H)\cdot\nabla H+F-\avg F,\\
 \partial_t H-\eta\Delta H+u\cdot\nabla H=(m+H)\cdot\nabla u_{\mathrm{osc}}.
 \end{cases}
\]
Let $E(t)=\|u_{\mathrm{osc}}(t)\|_{L^2}^2+\|H(t)\|_{L^2}^2$. We test the two equations
against $u_{\mathrm{osc}}$ and $H$, respectively, and add the resulting identities.
Since $\diver H=0$, the coupling terms cancel by
$\avg{(m+H)\cdot\nabla(u_{\mathrm{osc}}\cdot H)}=0$. Integration by parts and the
identity $\PP u_{\mathrm{osc}}=u_{\mathrm{osc}}$ now yield
\[
 \frac12 \frac{\mathrm d}{\mathrm dt}E(t)+\nu\|\nabla u_{\mathrm{osc}}\|_{L^2}^2+\eta\|\nabla H\|_{L^2}^2
 =(\PP F-\avg F,u_{\mathrm{osc}})\le \|\PP F-\avg F\|_{L^2}\sqrt{E(t)}.
\]
Dividing by $\sqrt{E(t)+\delta^2}$, integrating in time and letting
$\delta\downarrow0$, we obtain
\begin{equation}\label{4.24}
 \|u_{\mathrm{osc}}(t)\|_{L^2}\le\sqrt{E(t)}
 \le\int_0^t\|\PP F(\sigma)-\avg{F(\sigma)}\|_{L^2}\dd\sigma.
\end{equation}
Since $B_0=m$, the mean-zero potential $\phi$ satisfies $\phi(0)=0$.
Testing \eqref{4.1} with $\phi$ yields
\[
 \frac12\frac{\mathrm d}{\mathrm dt}\|\phi(t)\|_{L^2}^2+\eta\|\nabla \phi(t)\|_{L^2}^2
 =(m_1u_{\mathrm{osc}}^{(2)}-m_2u_{\mathrm{osc}}^{(1)},\phi)\le |m|\,\|u_{\mathrm{osc}}(t)\|_{L^2}\|\phi(t)\|_{L^2}.
\]
Using the same regularization as above, we integrate the resulting inequality
in time and apply \eqref{4.24} to bound $\|u_{\mathrm{osc}}(t)\|_{L^2}$.
Fubini's theorem and the Cauchy--Schwarz inequality yield
\begin{align}
 \|\phi(T)\|_{L^2}
 &\le |m|\int_0^T\|u_{\mathrm{osc}}(t)\|_{L^2}\dd t
 \le |m|\int_0^T(T-\sigma)\|\PP F(\sigma)-\avg{F(\sigma)}\|_{L^2}\dd\sigma \notag\\
 &\le \frac{|m|T^{3/2}}{\sqrt3}\|\PP F-\avg F\|_{L^2(0,T;L^2)}.
 \label{4.25}
\end{align}
Since $\phi(T)-\phi_1$ has zero mean, Poincar\'e's inequality yields
\[
 \|\phi(T)-\phi_1\|_{L^2}\le\|\nabla(\phi(T)-\phi_1)\|_{L^2}
  =\|B(T)-B_1\|_{L^2}<\eps.
\]
By the triangle inequality, \eqref{4.25} and
$\|\PP F-\avg F\|_{L^2}\le\|F\|_{L^2}$, we obtain \eqref{1.8}.
For the two localized forces in \eqref{2.9}, we have $\PP F-\avg F=g_2 f$.
Hence \eqref{4.25} also yields
\[
 \|f\|_{L^2}\|g_2\|_{L^2(0,T)}
 \ge\frac{\sqrt3\,(\|\phi_1\|_{L^2}-\eps)_+}{|m|\,T^{3/2}}.
 \qedhere
\]
\end{proof}

\section{Approximate controllability at a prescribed time}\label{sec:5}

Fix an integer $r\ge0$ and set $s=\max\{3,r\}$. We first approximate the induction and
diffusion steps of Section~\ref{sec:4} by alternating the unforced evolution $\mathcal S_t$
with instantaneous changes of velocity $R_{\wt u}(u,B)=(\wt u,B)$. We then approximate each $R_{\wt u}$
by smooth controls using Lemma~\ref{lem:pulse}. To keep the terminal time equal to $T$,
we shorten one unforced interval.

\subsection{Successive induction and diffusion steps}\label{sec:5.1}

\begin{lemma}\label{lem:compose-magnetic}
Let $\mathcal M_1,\ldots,\mathcal M_M$ be a finite sequence of operators,
each of the form $\mathcal I_{W^{(j)}}$ for a smooth divergence-free vector
field $W^{(j)}$ of zero mean, or $e^{\eta\sigma_j\Delta}$ for some $\sigma_j>0$.
Let $\sigma$ be the sum of the diffusion times.
For every pair $(u,B)$ of smooth divergence-free vector fields and all
$\lambda,\tau>0$, there exists a finite composition of maps $\mathcal S_t$ and
$R_{\wt u}$ that sends $(u,B)$ to a state $(0,\wt B)$ satisfying
\[
 \|\wt B-\mathcal M_M\cdots \mathcal M_1B\|_{H^s}<\lambda,\qquad
 \avg{\wt B}=\avg B.
\]
The total length $d$ of the unforced intervals satisfies $\sigma\le d<\sigma+\tau$.
\end{lemma}

\begin{proof}
If $M=0$, we simply apply $R_0$. Suppose that $M\ge1$.
By \eqref{3.3} and the contractivity of the heat semigroup in $H^s$,
there exists $L\ge1$ such that $\|\mathcal M_j H\|_{H^s}\le L\|H\|_{H^s}$
for every $j$. Set $\xi=\lambda/(2ML^M)$.
We first apply $R_0$ and set $\wt B^0=B$. At step $j$, $1\le j\le M$,
we pass from $(0,\wt B^{j-1})$ to a state $(0,\wt B^j)$ satisfying
\[
 \|\wt B^j-\mathcal M_j\wt B^{j-1}\|_{H^s}<\xi.
\]
If $\mathcal M_j=\mathcal I_{W^{(j)}}$, we apply
Proposition~\ref{prop:physical-general-flow} with $u_+=0$, error bound
$\xi$ and time bound $\tau/M$. If $\mathcal M_j=e^{\eta\sigma_j\Delta}$,
we divide the interval of length $\sigma_j$ into $J$ equal subintervals
and apply $\mathcal S_{\sigma_j/J}$ followed by $R_0$ on each subinterval.
By \eqref{3.8} in Lemma~\ref{lem:reset-heat} with $\ell=s+2$, we have
\[
 \|\wt B^j-e^{\eta\sigma_j\Delta}\wt B^{j-1}\|_{H^s}
 \le C_j \sigma_j^2/J<\xi
\]
for all sufficiently large $J$, since $\wt B^{j-1}$ is smooth and fixed
at this step. By linearity, the error at step $j$ is amplified by at most
$L^{M-j}$ under the remaining operators. Hence
\begin{equation}\label{5.1}
 \|\wt B^M-\mathcal M_M\cdots \mathcal M_1B\|_{H^s}
 \le \sum_{j=1}^M L^{M-j}\|\wt B^j-\mathcal M_j\wt B^{j-1}\|_{H^s}
 \le \xi ML^M<\lambda.
\end{equation}
Both $\mathcal S_t$ and $R_{\wt u}$ preserve the spatial mean of the magnetic field.
The intervals used to approximate diffusion have total length $\sigma$, whereas the total time
needed to approximate the induction operators is less than $\tau$.
\end{proof}

\subsection{Concatenation of smooth controls}\label{sec:5.2}

\begin{lemma}\label{lem:physical-replacements}
Let $z_j=(u_j,B_j)$, $0\le j\le P$, be pairs of smooth divergence-free vector fields.
Suppose that for each $1\le j\le P$ we have either
$z_j=\mathcal S_{d_j}z_{j-1}$ with $d_j>0$ or $z_j=R_{u_j}z_{j-1}$.
Assume that the unforced intervals have total length $T>0$.
For every $\lambda>0$, there exist controls $g_1,g_2\in C_c^\infty(0,T)$
such that the solution of \eqref{1.1} with initial state $z_0$ and
force $F=g_1F_1+g_2F_2$ satisfies
\[
 \|(u(T),B(T))-z_P\|_{\X^s}<\lambda,\qquad
 \avg{u(T)}=\avg{u_P}.
\]
\end{lemma}

\begin{proof}
Let $K$ be the number of maps $R_{u_j}$ in the composition.
If $K=0$, we take $g_1=g_2=0$. Otherwise, we introduce a control
interval of length $h$ for each $R_{u_j}$ and shorten one fixed unforced
interval of length $d_*>0$ by $Kh$. We shall choose $h>0$ so that
$Kh<d_*/2$. The total time is then $T$.

We first estimate the effects of perturbing the initial state and shortening
an unforced interval. On each such interval, let
$(u^j(t),B^j(t))=\mathcal S_tz_{j-1}$ be the reference solution.
Since there are finitely many intervals, we can choose a common upper bound $L\ge2$ for
the exponential factor in \eqref{2.7} at $t=d_j$ for all these solutions.
For any pair $z$ of smooth divergence-free vector fields with
$\|z-z_{j-1}\|_{\X^s}<(2L)^{-1}$, the right-hand side of \eqref{2.7} remains
below $1/2$ on $[0,d_j]$. Thus
\[
 \sup_{0\le t\le d_j}\|\mathcal S_tz-\mathcal S_tz_{j-1}\|_{\X^s}
 \le L\|z-z_{j-1}\|_{\X^s}.
\]
The projected equations and \eqref{2.1} imply
\[
 \|\partial_t\mathcal S_tz_{j-1}\|_{\X^s}
 \le C_s\Big(\nu\|u^j(t)\|_{H^{s+2}}+\eta\|B^j(t)\|_{H^{s+2}}
          +(\|u^j(t)\|_{H^{s+1}}+\|B^j(t)\|_{H^{s+1}})^2\Big).
\]
Since the reference solutions are smooth, these derivatives have a common bound $M$.
Integrating from $t$ to $d_j$ and using $z_j=\mathcal S_{d_j}z_{j-1}$, we obtain
\begin{equation}\label{5.2}
 \|\mathcal S_tz-z_j\|_{\X^s}\le L\|z-z_{j-1}\|_{\X^s}+M(d_j-t),
 \quad 0\le t\le d_j,
\end{equation}
whenever $\|z-z_{j-1}\|_{\X^s}<(2L)^{-1}$.

We next approximate the maps $R_{u_j}$ by smooth controls. Set
\[
 \xi=\frac{\min\{\lambda,(2L)^{-1}\}}{8PL^P}.
\]
For each $j$ with $z_j=R_{u_j}z_{j-1}$, apply
Lemma~\ref{lem:pulse} with reference initial state $z_{j-1}$, target
velocity $u_j$ and error bound $\xi$. Let $z(h)$ be the state at
time $h$ obtained by applying the same controls to the perturbed initial
state $z$. Since $(2L)^{-1}\le1/4$, the triangle inequality
and \eqref{2.12}--\eqref{2.13} yield
\begin{equation}\label{5.3}
 \|z(h)-z_j\|_{\X^s}\le 2\|z-z_{j-1}\|_{\X^s}+\xi+C_jh,
 \qquad \|z-z_{j-1}\|_{\X^s}<(2L)^{-1}.
\end{equation}
The reference states and $\xi$ are independent of $h$. We can therefore
choose a common $h>0$ such that \eqref{5.3} holds on each control
interval, $C_jh<\xi$ for all these intervals, $Kh<d_*/2$ and $MKh<\xi$.

We translate each control to its assigned interval and extend it by zero.
Since the individual controls are compactly supported in $(0,h)$, their
concatenation defines two functions $g_1,g_2\in C_c^\infty(0,T)$.
Let $e_j$ denote the distance in $\X^s$ between the controlled state at
the end of the $j$th interval and the reference state $z_j$. We claim that
\begin{equation}\label{5.4}
 e_0=0,\qquad e_j\le Le_{j-1}+2\xi,\qquad
 e_j\le 2\xi\sum_{i=0}^{j-1}L^i
 \le \tfrac14\min\{\lambda,(2L)^{-1}\}.
\end{equation}
Indeed, suppose that $e_{j-1}<(2L)^{-1}$. On an unforced interval,
\eqref{5.2} yields $e_j\le Le_{j-1}+MKh$. On a control interval,
\eqref{5.3} yields $e_j\le 2e_{j-1}+\xi+C_jh$. Since $L\ge2$, both
bounds imply the recurrence in \eqref{5.4}. Iteration up to step $j$
yields the last bound in \eqref{5.4}, which ensures $e_j<(2L)^{-1}$.
This proves the claim by induction. In particular, $e_P<\lambda$.

It remains to check the spatial mean of the terminal velocity.
By \eqref{1.4} and \eqref{2.12}, the time integral of the mean force
on the interval corresponding to $R_{u_j}$ is
$\avg{u_j}-\avg{u_{j-1}}$. This increment is independent of the
initial state on that interval. The mean velocity is conserved on every
unforced interval, including the shortened one. Summing the increments
therefore yields $\avg{u(T)}-\avg{u_0}=\avg{u_P}-\avg{u_0}$, as required.
\end{proof}

\subsection{Proofs of the main results}\label{sec:5.3}

\begin{proof}[Proof of Theorem~\ref{thm:main}]
Set $m=\avg{B_0}=\avg{B_1}$ and $\mu=\eps/(4\sqrt2)$.
To prove the first assertion of Corollary~\ref{cor:zero} at the same time,
we also allow $m=0$ provided that $B_1=0$.

\stepheading{Approximation of the target from $(0,m)$}
We first construct the final part of the trajectory, starting from $(0,m)$.
Continuous dependence will then determine how closely we need to approximate
$(0,m)$ in the first part of the construction.
If $B_1$ is nonconstant, then $m\ne0$. Write
$B_1=m+\nabla^\perp\phi_1$ with $\avg{\phi_1}=0$.
We apply Lemma~\ref{lem:magnetic-generation} to $\phi_1$ in $H^{s+1}$
with $t=T/16$ and error bound $\mu$. By the identities in Section~\ref{sec:4.1}
and the estimate $\|\nabla^\perp\phi\|_{H^s}\le\|\phi\|_{H^{s+1}}$,
the resulting vector fields $V,W$ satisfy
\[
 \|e^{(\eta T/16)\Delta}\mathcal I_W\mathcal I_V m-B_1\|_{H^s}<\mu.
\]
Starting from $(0,m)$, we apply Lemma~\ref{lem:compose-magnetic} to these three operators
with $\lambda=\mu$ and $\tau=T/16$. We then apply $R_{u_1}$.
Let $\mathcal G$ denote the resulting composition and $T_1$ the total
length of its unforced intervals. If $B_1=m$, we take
$\mathcal G=R_{u_1}$ and $T_1=0$. In either case,
\begin{equation}\label{5.5}
 T_1<T/8,\qquad \|\mathcal G(0,m)-(u_1,B_1)\|_{\X^s}<2\mu.
\end{equation}
We now vary the initial state while keeping $\mathcal G$ fixed.
As in Lemma~\ref{lem:physical-replacements}, choose a common $L\ge2$ in \eqref{5.2}.
On each unforced interval, an initial error smaller than $(2L)^{-1}$ is amplified
by at most a factor of $L$ at the end of the interval. Moreover,
\[
 \|R_{\wt u}(u,B)-R_{\wt u}(v,H)\|_{\X^s}=\|B-H\|_{H^s}\le \|(u,B)-(v,H)\|_{\X^s}.
\]
If $B_1\ne m$, let $n$ be the number of maps in $\mathcal G$ and set $\rho_*=L^{-n}\min\{\mu,(2L)^{-1}\}$.
If $\|z-(0,m)\|_{\X^s}<\rho_*$, induction using \eqref{5.2} bounds the error after
$j$ maps by $L^j\|z-(0,m)\|_{\X^s}<(2L)^{-1}$ for $1\le j\le n$. If $B_1=m$, the map $\mathcal G=R_{u_1}$
is $1$-Lipschitz, so we can take $\rho_*=\mu$. In both cases,
for every pair $z$ of smooth divergence-free vector fields,
\begin{equation}\label{5.6}
 \|z-(0,m)\|_{\X^s}<\rho_*\quad\Longrightarrow\quad
 \|\mathcal G(z)-\mathcal G(0,m)\|_{\X^s}<\mu.
\end{equation}

\stepheading{Stability of $(0,m)$ for the unforced system}
Suppose that the initial data satisfy $\avg u=0$ and $\avg B=m$.
These means are conserved when $F=0$. Setting $H=B-m$ and applying the Leray projection to the momentum equation, we obtain
\[
 \begin{cases}
 \partial_t u-\nu\Delta u+\PP\big((u\cdot\nabla)u-(H\cdot\nabla)H\big)
       =(m\cdot\nabla)H,\\
 \partial_t H-\eta\Delta H+(u\cdot\nabla)H-(H\cdot\nabla)u
       =(m\cdot\nabla)u.
 \end{cases}
\]
For each multi-index $\alpha$ with $|\alpha|\le s$, the terms involving
$m$ cancel in the energy estimate by periodicity. Indeed,
\[
 ((m\cdot\nabla)D^\alpha H,D^\alpha u)
 +((m\cdot\nabla)D^\alpha u,D^\alpha H)
 =\int_{\T} m\cdot\nabla(D^\alpha u\cdot D^\alpha H)\dd x=0.
\]
Set $E=\|u\|_{H^s}^2+\|H\|_{H^s}^2$. It follows from
\eqref{2.3} and \eqref{2.4} that
\[
 \frac{\mathrm d}{\mathrm dt}E(t)+2\nu\|\nabla u\|_{H^s}^2+2\eta\|\nabla H\|_{H^s}^2\le C_s E^{3/2}.
\]
Let $\kappa=\min\{\nu,\eta\}$. Since both $u$ and $H$ have zero mean,
Poincar\'e's inequality implies
\[
 \frac{\mathrm d}{\mathrm dt}E(t)+(2\kappa-C_s\sqrt E)E\le0.
\]
Choose $\delta>0$ so that $2\delta<\min\{\rho_*,\kappa/(2C_s)\}$.
Suppose $\sqrt{E(0)}<2\delta$. As long as $C_s\sqrt{E(t)}\le\kappa$,
we have $E(t)\le E(0)e^{-\kappa t}$. Since $C_s\sqrt{E(0)}<\kappa/2$,
this bound holds for all $t\ge0$ by continuity. Thus
\begin{equation}\label{5.7}
 \|\mathcal S_t(u,B)-(0,m)\|_{\X^s}
 \le e^{-\kappa t/2}\|(u,B)-(0,m)\|_{\X^s}<\rho_*,\qquad t\ge0.
\end{equation}

\stepheading{Approximation of $(0,m)$ and completion of the proof}
Write $B_0=m+\nabla^\perp\phi_0$ with $\avg{\phi_0}=0$.
We apply Lemma~\ref{lem:two-shears} to $\phi_0$ with $t_1=t_2=T/32$
and error bound $\delta$ in $H^{s+1}$. Since
$\|B-m\|_{H^s}\le\|\phi\|_{H^{s+1}}$ for $B=m+\nabla^\perp\phi$,
the two shear flows, each followed by diffusion, reduce the $H^s$ distance
of the magnetic field from $m$ to less than $\delta$.
By Lemma~\ref{lem:compose-magnetic} with $\lambda=\delta$ and $\tau=T/16$,
there exists a finite composition of maps $\mathcal S_t$ and $R_{\wt u}$
that sends $(u_0,B_0)$ to a state $(0,\wt B_0)$ satisfying
\[
 \avg{\wt B_0}=m,\qquad \|\wt B_0-m\|_{H^s}<2\delta.
\]
The unforced intervals in this composition have total length $T_0<T/8$.
Starting from $(0,\wt B_0)$, we solve the unforced system for
$d_*=T-T_0-T_1>3T/4$ and then apply $\mathcal G$.
By \eqref{5.7}, the state at the end of this interval is within $\rho_*$
of $(0,m)$ in $\X^s$. Hence \eqref{5.6} and \eqref{5.5} imply
\[
 \begin{aligned}
 &\|\mathcal G\mathcal S_{d_*}(0,\wt B_0)-(u_1,B_1)\|_{\X^s}\\
 &\quad\le
 \|\mathcal G\mathcal S_{d_*}(0,\wt B_0)-\mathcal G(0,m)\|_{\X^s}
 +\|\mathcal G(0,m)-(u_1,B_1)\|_{\X^s}<3\mu.
 \end{aligned}
\]
The unforced intervals now have total length $T$, and the last map
is $R_{u_1}$. Applying Lemma~\ref{lem:physical-replacements} with
$\lambda=\mu$ and shortening the interval of length $d_*$, we obtain smooth
controls such that $\avg{u(T)}=\avg{u_1}$. Since $s\ge r$, we have
\[
 \|u(T)-u_1\|_{H^r}+\|B(T)-B_1\|_{H^r}
 \le\sqrt2\,\|(u(T),B(T))-(u_1,B_1)\|_{\X^s}<4\sqrt2\,\mu=\eps.
\]
The regularity follows from Section~\ref{sec:2.1} and the optimality from \eqref{1.5}.
\end{proof}

\begin{proof}[Proof of Corollary~\ref{cor:zero}]
The first assertion follows from the preceding proof with $m=B_1=0$.
To prove the second assertion, write $B(t)=\nabla^\perp\phi(t)$ with
$\avg{\phi(t)}=0$. By \eqref{4.2} and Poincar\'e's inequality,
\[
 \begin{aligned}
 \|B(T)-B_0\|_{L^2}
 &=\|\nabla(\phi(T)-\phi_0)\|_{L^2}\ge\|\phi(T)-\phi_0\|_{L^2}\\
 &\ge \|\phi_0\|_{L^2}-\|\phi(T)\|_{L^2}
 \ge (1-e^{-\eta T})\|\phi_0\|_{L^2}.
 \end{aligned}
\]
For $B_0\ne0$ and $T>0$, this lower bound is strictly positive
and independent of the control.
\end{proof}

\begin{proof}[Proof of Corollary~\ref{cor:ns}]
Fix $\eta>0$ and apply Corollary~\ref{cor:zero} with $B_0=0$.
Testing the induction equation against $B$ in $L^2$ and using
$\diver u=0$, we obtain
\[
 \frac12\frac{\mathrm d}{\mathrm dt}\|B\|_{L^2}^2+\eta\|\nabla B\|_{L^2}^2
 =\int_{\T} (B\cdot\nabla)u\cdot B\dd x
 \le \|\nabla u\|_{L^\infty}\|B\|_{L^2}^2.
\]
Since $\nabla u\in L^1(0,T;L^\infty)$, Gronwall's inequality implies
$B\equiv0$ on $[0,T]$. Thus \eqref{1.1} reduces to \eqref{1.7},
and \eqref{1.6} yields both the approximation of $u_1$ and the identity
$\avg{u(T)}=\avg{u_1}$. Since $\avg{u_1}$ is arbitrary, \eqref{1.5}
requires at least two forces with linearly independent spatial means.
\end{proof}

\begin{remark}\label{rem:5.1}
The controls in Theorem~\ref{thm:main} can produce a zero of the
magnetic field even when the initial field is a nonzero constant.
Indeed, let $B_0=e_1=(1,0)$ and $B_1(x)=(1-2\cos x_2,\sin x_1)$.
Then $\diver B_1=0$, $\avg{B_1}=e_1$ and, at $x_*=(0,\pi/3)$,
\[
 B_1(x_*)=0,\qquad
 M_*=DB_1(x_*)=\begin{pmatrix}0&\sqrt3\\1&0\end{pmatrix},\qquad
 \det M_*=-\sqrt3.
\]
In local Euclidean coordinates on $\T$, let $D$ be the open disk of
radius $d$ centered at $x_*$. Since $|M_*y|\ge|y|$, Taylor's theorem
implies that for all sufficiently small $d>0$,
\[
 |B_1(x)-M_*(x-x_*)|\le Cd^2<d/2,\qquad
 |B_1(x)|\ge d/2\quad (x\in\partial D).
\]
Thus the straight-line homotopy between $M_*(x-x_*)$ and $B_1(x)$
does not vanish on $\partial D$. By homotopy invariance of the Brouwer degree,
\[
 \deg(B_1,D,0)=\operatorname{sgn}\det M_*=-1.
\]
Let $C_{\mathrm{emb}}$ be the norm of the embedding
$H^2(\T)\hookrightarrow C^0(\T)$. Applying Theorem~\ref{thm:main} with
$r=2$ and $\eps<d/(2C_{\mathrm{emb}})$, we obtain
$\|B(T)-B_1\|_{C^0}<d/2$. The straight-line homotopy between
$B_1$ and $B(T)$ also avoids the origin on $\partial D$. Hence
\[
 \deg(B(T),D,0)=-1,\qquad B(T,x)=0\quad\text{for some }x\in D.
\]
For the ideal induction equation, an initially constant field $e_1$ remains nonzero
at every point. Indeed, \eqref{3.1} implies $(\mathcal T_X e_1)(X(y))=DX(y)e_1\ne0$
since the flow map $X$ is a diffeomorphism.
\end{remark}

\section*{Statements and Declarations}

\noindent\textbf{Competing interests.}
The authors declare that they have no competing interests.

\medskip
\noindent\textbf{Data availability.}
No datasets were generated or analysed during the current study.

\needspace{6\baselineskip}
\section*{Declaration of AI use}
OpenAI’s GPT was used to assist with language editing, consistency checking, and the organization
of the manuscript. The authors take full responsibility for the mathematical content and the final
manuscript.

\needspace{10\baselineskip}
\pdfbookmark[1]{References}{bibliography}
\hypersetup{pdfborder={0 0 0}}

\end{document}